\documentclass[12pt]{article}%
\usepackage{amssymb}
\usepackage{amsfonts}
\usepackage{amsmath}
\usepackage{geometry}
\usepackage{graphicx}%
\providecommand{\U}[1]{\protect\rule{.1in}{.1in}}
\newtheorem{theorem}{Theorem}

\newtheorem{corollary}[theorem]{Corollary}

\newtheorem{definition}[theorem]{Definition}
\newtheorem{example}[theorem]{Example}

\newtheorem{lemma}[theorem]{Lemma}

\newtheorem{problem}[theorem]{Problem}

\newtheorem{remark}[theorem]{Remark}

\newenvironment{proof}[1][Proof]{\noindent\textbf{#1.} }{\ \rule{0.5em}{0.5em}}
\begin{document}

\title{Rational rotations of three dimensional Euclidean space}
\author{N J Wildberger\\School of Mathematics and Statistics UNSW Sydney}
\date{Oct 2026}
\maketitle

\begin{abstract}
We give an algebraic and projective account of rotations of three dimensional
space over a field of characteristic not two. No angles, circular functions or
unit-vector normalizations are required. On the affine chart the main objects
are the \textbf{half spread}, which measures the amount of a rotation, and the
\textbf{anchor}, an antisymmetric matrix which determines every rotation
except a half turn. The associated \textbf{cap} is a Cayley transform. Passing
from anchors to quaternion proportions removes the exceptional cases: the
non-null points of $P^{3}\left(  \mathbb{F}\right)  $ form a group which maps
bijectively and multiplicatively onto $SO\left(  3,\mathbb{F}\right)  $. Over
$\mathbb{Q}$ every projective point is non-null, so $SO\left(  3,\mathbb{Q}%
\right)  $ is $P^{3}\left(  \mathbb{Q}\right)  $ equipped with the projective
quaternion product. The square class of the quaternion quadrance is the spinor
norm. It is onto $\mathbb{Q}^{+}/\left(  \mathbb{Q}^{\ast}\right)  ^{2}$, and
consequently rational unit quaternions reach only a subgroup of infinite index
of $SO\left(  3,\mathbb{Q}\right)  $. Quaternion rays nevertheless give a
two--to--one cover of all rational rotations; over the real numbers this
reduces to the familiar $SU\left(  2\right)  =Spin\left(  3\right)  $ picture.
A $2\times2$ matrix model makes the connection with Pauli matrices explicit
and places the Euclidean theory beside the corresponding algebraic theory of
rotations and boosts in three dimensional relativistic geometry, developed in
a companion paper.

\end{abstract}

\section{Introduction}

\label{sec:intro}

Rotations occur throughout geometry and physics. They describe rigid motion,
attitude, angular momentum, molecular and crystal orientation, robotics and
computer graphics. Their standard descriptions use rotation matrices, Euler
angles, Rodrigues parameters or unit quaternions. These are closely related,
but the usual presentation mixes algebraic operations with angles,
trigonometric functions and normalizations.

There is a simpler algebraic core. It goes back to Euler and especially to
Rodrigues \cite{Euler}, \cite{Rodrigues}. Rodrigues found both an explicit
formula for a rotation and a composition law for the corresponding parameters,
before Hamilton introduced quaternions \cite{Gray}, \cite{AltmannScandal}. The
Cayley transform and quaternion algebra later put these formulas into a
broader setting \cite{Cayley1}, \cite{Hamilton}, \cite{AltmannBook}.

This paper develops that algebraic core over a general field $\mathbb{F}$ of
characteristic not two. The rational field $\mathbb{Q}$ is our main example.
We use addition, multiplication and division, together with projective
proportions. Angles and circular functions are not part of the definitions. In
this respect the paper continues the program of rational trigonometry
\cite{WildbergerDP}, \cite{WildbergerAffProj}, in which quadrance and spread
replace distance and angle.

Three objects organize the affine theory. The \textbf{half spread} $p$
measures the amount of a rotation. The \textbf{anchor} is an antisymmetric
matrix, or equivalently a vector, attached to every rotation which is not a
half turn. The \textbf{cap} of an anchor $A$,
\[
c\left(  A\right)  =\left(  I+A\right)  \left(  I-A\right)  ^{-1},
\]
recovers the rotation from the anchor. Composition of rotations then becomes a
rational operation on anchor vectors.

The affine description is useful but incomplete. Half turns have no finite
anchor. The anchor product has a forbidden denominator. Its associativity is
therefore only conditional. Over fields with null vectors there is also an
excluded quadric of anchors. All of these effects come from using one affine
chart of a projective object.

The projective object is a quaternion proportion
\[
\left(  x:v\right)  =\left(  x:t:r:s\right)  .
\]
For a non-null proportion we define
\[
\rho\left(  x:v\right)  =I+\frac{2\left(  xA_{v}+A_{v}^{2}\right)  }
{x^{2}+Q\left(  v\right)  }.
\]
Here $Q\left(  v\right)  \equiv t^{2}+r^{2}+s^{2}$, and $A_{v}$ is the anchor
of $v=\left(  t,r,s\right)  $, the antisymmetric matrix defined in Section
\ref{sec:anchors}. The main theorem says that these proportions give all
rotations, uniquely, and that quaternion multiplication gives composition.
Over $\mathbb{Q}$ the quadratic form
\[
x^{2}+t^{2}+r^{2}+s^{2}
\]
has no non-zero null vectors. Thus every point of $P^{3}\left(  \mathbb{Q}%
\right)  $ represents a rational rotation.

Here is a first example. Take
\[
\left(  x:t:r:s\right)  =\left(  2:1:2:3\right)  .
\]
Then
\[
\rho\left(  2:1:2:3\right)  =\frac{1}{9}\left(
\begin{array}
[c]{ccc}%
-4 & 8 & -1\\
-4 & -1 & 8\\
7 & 4 & 4
\end{array}
\right)  .
\]
The rows are mutually perpendicular, each has quadrance $1$, and the
determinant is $1$. The vector $\left(  1,2,3\right)  $ is fixed, so it gives
the axis. The half spread is
\[
p=\frac{1^{2}+2^{2}+3^{2}}{2^{2}+1^{2}+2^{2}+3^{2}} =\frac{7}{9},
\]
and this is also
\[
p=\frac{3-\operatorname*{tr}\rho}{4}.
\]
The inverse is represented by $\left(  2:-1:-2:-3\right)  $. Composition with
another rotation requires only the four component quaternion product. No
normalization is involved.

\subsection*{The classical dictionary}

For comparison only, suppose that $\mathbb{F}=\mathbb{R}$ and that the
rotation is described classically by a unit axis $n$ and an angle $\theta$.
With our sign conventions one may choose the quaternion proportion
\[
\left(  \cos\frac{\theta}{2}:n\sin\frac{\theta}{2}\right)  .
\]
On the affine chart where $\cos\frac{\theta}{2}\neq0$, the anchor vector is
\[
v=n\tan\frac{\theta}{2}.
\]
The half spread and the rotation spread are
\[
p=\sin^{2}\frac{\theta}{2}, \qquad s=4p\left(  1-p\right)  =\sin^{2}\theta,
\]
and the anchor quadrance is
\[
Q\left(  v\right)  =\tan^{2}\frac{\theta}{2} =\frac{p}{1-p}.
\]
These identities connect the present theory with the usual one. They are not
definitions here. The algebraic quantities on the right continue to make sense
over $\mathbb{Q}$, finite fields and other computational fields where the
angle $\theta$ has no role.

This dictionary is also useful in physics. Over $\mathbb{R}$ a non-zero
quaternion can be normalized to unit quadrance, and the unit quaternions give
$SU\left(  2\right)  =Spin\left(  3\right)  $, with the familiar two--to--one
map onto $SO\left(  3,\mathbb{R}\right)  $ \cite{AltmannBook}. Over
$\mathbb{Q}$ this normalization usually leaves the rational field. The
projective theory does not. In fact the rational unit quaternions reach only
the kernel of a square class homomorphism, the spinor norm, and that kernel
has infinite index in $SO\left(  3,\mathbb{Q}\right)  $. Quaternion rays still
give a two--to--one cover of all rational rotations. This distinction between
normalization and projectivization is one of the main arithmetic points of the paper.

There is a parallel relativistic theory. Replacing the positive quadratic form
by one of signature $\left(  1,2\right)  $ leads to the rotations and boosts
of three dimensional Minkowski geometry. The corresponding four dimensional
algebra is a $2\times2$ matrix algebra rather than the Euclidean quaternion
division algebra over $\mathbb{Q}$. The same projective ideas, including null
directions and parabolic transformations, continue to apply. We develop that
theory in the companion paper \cite{WildbergerRelativistic}. The matrix model
of Section \ref{subsec:matrix} displays the Euclidean and relativistic
theories side by side.

The paper proceeds as follows. Sections \ref{sec:vector} and \ref{sec:anchors}
develop the vector and anchor algebra. Section \ref{sec:reflections} treats
reflections and half turns. Sections \ref{sec:cap}--\ref{sec:anchorrot}
introduce the cap, half spread and anchor of a rotation. Section
\ref{sec:handedness} gives an algebraic orientation test, and Section
\ref{sec:product} gives the anchor composition law. Section
\ref{sec:breakdowns} isolates the limits of the affine chart. Section
\ref{sec:projective} passes to quaternion proportions and proves the
projective rotation theorem. Section \ref{sec:obstruction} studies the
spinor-norm obstruction over $\mathbb{Q}$.

\section{Quadrances, spreads and vector algebra}

\label{sec:vector}

Throughout, $\mathbb{F}$ is a field of characteristic not two. The rational
case $\mathbb{F}=\mathbb{Q}$ is primary, and finite fields form the other main
family of examples. Vectors are row vectors
\[
v\equiv\left(  t,r,s\right)  \in\mathbb{F}^{3}%
\]
with the \textbf{dot product}
\[
v_{1}\cdot v_{2}\equiv v_{1}v_{2}^{T}=t_{1}t_{2}+r_{1}r_{2}+s_{1}s_{2}%
\]
and the \textbf{cross product}
\[
v_{1}\times v_{2}\equiv\left(  r_{1}s_{2}-r_{2}s_{1},s_{1}t_{2}-s_{2}%
t_{1},t_{1}r_{2}-t_{2}r_{1}\right)  .
\]
Vectors $v_{1}$ and $v_{2}$ are \textbf{perpendicular} exactly when
$v_{1}\cdot v_{2}=0$. For a non-zero vector $v$ we write $\left[  v\right]  $
for the \textbf{line} it spans, the set of scalar multiples of $v$.

\begin{definition}
The \textbf{quadrance} of the vector $v=\left(  t,r,s\right)  $ is
\[
Q\left(  v\right)  \equiv v\cdot v=t^{2}+r^{2}+s^{2}.
\]
The vector $v$ is \textbf{null} exactly when $Q\left(  v\right)  =0$.
\end{definition}

The zero vector is always null. Other null vectors may or may not exist. This
distinction will matter throughout the paper.

\begin{theorem}
[Null vectors]Over an ordered field, and in particular over $\mathbb{Q}$, the
only null vector is $0$. Over any finite field of odd characteristic there
exist non-zero null vectors.
\end{theorem}

\begin{proof}
Over an ordered field a sum of squares vanishes only when each term does. Over
a finite field $\mathbb{F}_{q}$ with $q$ odd, the squares number $\left(
q+1\right)  /2$ including $0$, so the sets $\left\{  t^{2}:t\in\mathbb{F}%
_{q}\right\}  $ and $\left\{  -1-r^{2}:r\in\mathbb{F}_{q}\right\}  $, each of
size $\left(  q+1\right)  /2$, must intersect; any common value gives
$t^{2}+r^{2}+1=0$ and hence the non-zero null vector $\left(  t,r,1\right)  $.
\end{proof}

\begin{example}
Over $\mathbb{F}_{5}$ the vector $\left(  1,2,0\right)  $ is null, since
$1+4=0$. Note that a non-zero null vector is perpendicular to itself.
\end{example}

\begin{definition}
The \textbf{spread} between non-null vectors $v_{1}$ and $v_{2}$ is
\[
s\left(  v_{1},v_{2}\right)  \equiv1-\frac{\left(  v_{1}\cdot v_{2}\right)
^{2}}{Q\left(  v_{1}\right)  Q\left(  v_{2}\right)  }.
\]

\end{definition}

The spread is unchanged when $v_{1}$ or $v_{2}$ is multiplied by a non-zero
scalar, so it is a quantity attached to the pair of lines $\left[
v_{1}\right]  $ and $\left[  v_{2}\right]  $. For non-null vectors, $s\left(
v_{1},v_{2}\right)  =1$ exactly when $v_{1}$ and $v_{2}$ are perpendicular.

The vector identities needed below are polynomial identities in the
coordinates, so they hold over any field. We record them here.

\begin{theorem}
[Vector algebra]For any vectors $u,v,w,z$ in $\mathbb{F}^{3}$:

1. (Scalar triple product) $\left(  u\times v\right)  \cdot w=\det\left(
\begin{array}
[c]{c}%
u\\
v\\
w
\end{array}
\right)  $, and in particular $\left(  u\times v\right)  \cdot u=\left(
u\times v\right)  \cdot v=0$;

2. (Vector triple product) $u\times\left(  v\times w\right)  =v\left(  u\cdot
w\right)  -w\left(  u\cdot v\right)  $;

3. (Binet--Cauchy identity) $\left(  u\times v\right)  \cdot\left(  w\times
z\right)  =\left(  u\cdot w\right)  \left(  v\cdot z\right)  -\left(  u\cdot
z\right)  \left(  v\cdot w\right)  $.
\end{theorem}

The same algebra extends to any non-degenerate symmetric bilinear form on
$\mathbb{F}^{3}$, with the corresponding generalised vector product; see
\cite{NotowidigdoThesis}, \cite{NotowidigdoWildbergerVP}. Here we use only the
Euclidean form.

\begin{theorem}
[Lagrange identity]For any vectors $v_{1}$ and $v_{2}$,
\[
\left(  v_{1}\cdot v_{2}\right)  ^{2}+Q\left(  v_{1}\times v_{2}\right)
=Q\left(  v_{1}\right)  Q\left(  v_{2}\right)
\]
and consequently for non-null $v_{1},v_{2}$
\[
s\left(  v_{1},v_{2}\right)  =\frac{Q\left(  v_{1}\times v_{2}\right)
}{Q\left(  v_{1}\right)  Q\left(  v_{2}\right)  }.
\]

\end{theorem}

\begin{proof}
The Lagrange identity is the case $w=v_{1},z=v_{2}$ of the Binet--Cauchy
identity. The spread formula follows by dividing by $Q\left(  v_{1}\right)
Q\left(  v_{2}\right)  $.
\end{proof}

Two consequences will be useful. If $v_{1}$ and $v_{2}$ are non-null but
$v_{1}\times v_{2}$ is non-zero and null, then $s\left(  v_{1},v_{2}\right)
=0$ although the two lines are distinct. Thus zero spread need not mean
equality of lines over a field with null vectors. Over an ordered field the
spread of two non-zero vectors lies between $0$ and $1$.

We also need the following elementary polynomial principle.

\begin{lemma}
[Vanishing lemma]Let $g$ and $h$ be polynomials in finitely many variables
with rational coefficients, with $h$ not the zero polynomial. If $g$ vanishes
at every rational point at which $h$ does not vanish, then $g$ is the zero polynomial.
\end{lemma}

\begin{proof}
The product $gh$ vanishes at every rational point. A polynomial over an
infinite field which vanishes at every point is the zero polynomial, by
induction on the number of variables, since a non-zero polynomial in one
variable has only finitely many roots. So $gh=0$, and since the polynomial
ring has no zero divisors and $h\neq0$, $g=0$.
\end{proof}

Hence an integral polynomial identity proved on a non-empty rational generic
locus is an identity over every field.

\section{Anchors}

\label{sec:anchors}

We now encode vectors by antisymmetric matrices.

\begin{definition}
The \textbf{anchor} of the vector $v=\left(  t,r,s\right)  $ is the matrix
\[
A_{v}\equiv\left(
\begin{array}
[c]{ccc}%
0 & s & -r\\
-s & 0 & t\\
r & -t & 0
\end{array}
\right)  .
\]

\end{definition}

The map $v\mapsto A_{v}$ is a linear bijection from $\mathbb{F}^{3}$ onto the
space
\[
so\left(  3\right)  \equiv\left\{  A:A^{T}=-A\right\}
\]
of antisymmetric $3\times3$ matrices. The anchor acts on vectors as a cross product:

\begin{lemma}
[Cross product lemma]For any vectors $v$ and $w$,
\[
wA_{v}=v\times w.
\]
In particular $vA_{v}=0$.
\end{lemma}

\begin{proof}
Both sides are bilinear in $\left(  v,w\right)  $, so it suffices to check the
nine cases where $v$ and $w$ are standard basis vectors, which is immediate.
\end{proof}

For row vectors $v$ and $w$ we write $w^{T}v$ for the $3\times3$ matrix with
entries $\left(  w^{T}v\right)  _{ij}=w_{i}v_{j}$. The main anchor identity is
the following.

\begin{theorem}
[Anchor product identity]For any vectors $v$ and $w$,
\[
A_{v}A_{w}=w^{T}v-\left(  v\cdot w\right)  I.
\]

\end{theorem}

\begin{proof}
For any vector $x$, the cross product lemma and the vector triple product
identity of Section \ref{sec:vector} give
\[
x\left(  A_{v}A_{w}\right)  =\left(  v\times x\right)  A_{w}=w\times\left(
v\times x\right)  =v\left(  w\cdot x\right)  -x\left(  w\cdot v\right)
=x\left(  w^{T}v-\left(  v\cdot w\right)  I\right)
\]
and two matrices agreeing on all row vectors $x$ are equal.
\end{proof}

Note the reversal of order between the left and right sides. The identity has
the following immediate consequences.

\begin{corollary}
For any vectors $v$ and $w$:

1. $A_{v}^{2}=v^{T}v-Q\left(  v\right)  I$;

2. $A_{v}A_{w}-A_{w}A_{v}=w^{T}v-v^{T}w=A_{w\times v}$;

3. $A_{v}A_{w}A_{v}=-\left(  v\cdot w\right)  A_{v}$;

4. $\operatorname*{tr}\left(  A_{v}A_{w}\right)  =-2\left(  v\cdot w\right)  $.
\end{corollary}

\begin{proof}
For 1, set $w=v$ in the identity. For 2, subtract the identity from its
transpose--swap; that the antisymmetric matrix $w^{T}v-v^{T}w$ is the anchor
of $w\times v$ is checked on basis vectors, or by applying the cross product
lemma and the vector triple product identity once more. For 3,
\[
A_{v}A_{w}A_{v}=\left(  w^{T}v-\left(  v\cdot w\right)  I\right)  A_{v}%
=w^{T}\left(  vA_{v}\right)  -\left(  v\cdot w\right)  A_{v}=-\left(  v\cdot
w\right)  A_{v}%
\]
using $vA_{v}=0$. For 4, $\operatorname*{tr}\left(  w^{T}v\right)  =v\cdot w$,
so the trace of the identity is $\left(  v\cdot w\right)  -3\left(  v\cdot
w\right)  $.
\end{proof}

Part 4 gives a natural bilinear form on the anchor space.

\begin{definition}
The \textbf{anchor form} of anchors $A$ and $B$ is
\[
A\cdot B\equiv-\frac{1}{2}\operatorname*{tr}\left(  AB\right)  ,
\]
and the \textbf{quadrance} of an anchor is $Q\left(  A\right)  \equiv A\cdot A
$.
\end{definition}

\begin{theorem}
[Isometry]For any vectors $v$ and $w$,
\[
A_{v}\cdot A_{w}=v\cdot w\qquad\text{and}\qquad Q\left(  A_{v}\right)
=Q\left(  v\right)  ,
\]
so $v\mapsto A_{v}$ is an isometry between $\mathbb{F}^{3}$ with the dot
product and $so\left(  3\right)  $ with the anchor form.
\end{theorem}

\begin{theorem}
[Characteristic polynomial of an anchor]The characteristic polynomial of
$A_{v}$ is
\[
\det\left(  XI-A_{v}\right)  =X\left(  X^{2}+Q\left(  v\right)  \right)
=X^{3}+Q\left(  v\right)  X.
\]

\end{theorem}

\begin{proof}
The coefficient of $X^{2}$ is $-\operatorname*{tr}A_{v}=0$; the coefficient of
$X$ is the sum of the principal $2\times2$ minors, namely $s^{2}+r^{2}%
+t^{2}=Q\left(  v\right)  $; and $\det A_{v}=0$ since $A_{v}$ is an
antisymmetric matrix of odd size:
\[
\det A_{v}=\det A_{v}^{T}=\det\left(  -A_{v}\right)  =\left(  -1\right)
^{3}\det A_{v}=-\det A_{v}%
\]
so that $2\det A_{v}=0$, and the characteristic is not two.
\end{proof}

\section{Reflections and half turns}

\label{sec:reflections}

A \textbf{rotation} is a $3\times3$ matrix $\rho$ over $\mathbb{F}$ with
$\rho\rho^{T}=I$ and $\det\rho=1$. Since $\left(  w_{1}\rho\right)
\cdot\left(  w_{2}\rho\right)  =w_{1}\rho\rho^{T}w_{2}^{T}=w_{1}\cdot w_{2}$,
rotations preserve the dot product. The rotations form a group $SO\left(
3,\mathbb{F}\right)  $, also written $SO\left(  3\right)  $; the matrices
satisfying only $\rho\rho^{T}=I$ form the group $O\left(  3\right)  $.

\begin{definition}
For a non-null vector $v$, the \textbf{reflection} in $v$ is the matrix
\[
\sigma_{v}\equiv I-\frac{2}{Q\left(  v\right)  }v^{T}v.
\]

\end{definition}

Since $\sigma_{\lambda v}=\sigma_{v}$ for any non-zero scalar $\lambda$, the
reflection depends only on the line $\left[  v\right]  $. Geometrically
$\sigma_{v}$ is the reflection in the plane perpendicular to $v$: this is the
content of parts 2 and 3 of the following.

\begin{theorem}
[Reflections]For a non-null vector $v$:

1. $\sigma_{v}$ is symmetric and $\sigma_{v}^{2}=I$;

2. $v\sigma_{v}=-v$;

3. $w\sigma_{v}=w$ exactly when $w\cdot v=0$;

4. $\sigma_{v}\in O\left(  3\right)  $;

5. $\det\sigma_{v}=-1$.
\end{theorem}

\begin{proof}
Symmetry is visible. Since $\left(  v^{T}v\right)  \left(  v^{T}v\right)
=v^{T}\left(  vv^{T}\right)  v=Q\left(  v\right)  v^{T}v$,
\[
\sigma_{v}^{2}=I-\frac{4}{Q\left(  v\right)  }v^{T}v+\frac{4}{Q\left(
v\right)  ^{2}}Q\left(  v\right)  v^{T}v=I
\]
which gives 1, and 4 follows since $\sigma_{v}^{T}=\sigma_{v}$. For 2 and 3,
$w\sigma_{v}=w-\frac{2\left(  w\cdot v\right)  }{Q\left(  v\right)  }v$, which
is $-v$ when $w=v$ and is $w$ exactly when $w\cdot v=0$. For 5: since $v$ is
non-null, $v$ does not lie in the plane $v^{\perp}\equiv\left\{  w:w\cdot
v=0\right\}  $, which has dimension two; choosing a basis of $\mathbb{F}^{3}$
consisting of $v$ and a basis of $v^{\perp}$, the matrix of $\sigma_{v}$ is
diagonal with entries $-1,1,1$ by 2 and 3.
\end{proof}

Note the essential role of non-nullity: for a non-zero null vector $v$ the
expression defining $\sigma_{v}$ is meaningless, and indeed $v$ lies in its
own perpendicular plane, so there is no reflection interchanging the sides of
that plane along $v$.

\begin{definition}
For a non-null vector $v$, the \textbf{half turn} about the line $\left[
v\right]  $ is
\[
\rho_{\left[  v\right]  }\equiv-\sigma_{v}=-I+\frac{2}{Q\left(  v\right)
}v^{T}v.
\]

\end{definition}

\begin{theorem}
[Half turns]For a non-null vector $v$: the half turn $\rho_{\left[  v\right]
}$ lies in $SO\left(  3\right)  $, fixes $v$, negates every vector
perpendicular to $v$, and satisfies $\rho_{\left[  v\right]  }^{2}=I$. It is
the unique $3\times3$ matrix which fixes $v$ and negates every vector
perpendicular to $v$, and its fixed vectors are exactly the vectors of
$\left[  v\right]  $ together with $0$. Consequently distinct non-null lines
have distinct half turns.
\end{theorem}

\begin{proof}
The first assertions follow from the previous theorem after multiplication by
$-I$, using $\det\left(  -\sigma_{v}\right)  =\left(  -1\right)  ^{3}%
\det\sigma_{v}=1$. As in the proof of part 5 there, $\mathbb{F}^{3}$ is the
direct sum of $\left[  v\right]  $ with $v^{\perp}$, so a matrix is determined
by its action on $v$ and on $v^{\perp}$, which gives uniqueness. Writing any
vector as $w=\lambda v+w^{\prime}$ with $w^{\prime}\in v^{\perp}$, we have
$w\rho_{\left[  v\right]  }=\lambda v-w^{\prime}$, which equals $w$ precisely
when $2w^{\prime}=0$, that is $w^{\prime}=0$. So the line $\left[  v\right]  $
is recovered from $\rho_{\left[  v\right]  }$.
\end{proof}

Two reflections are enough to produce every rotation.

\begin{theorem}
[Two reflections theorem]Every rotation $\rho\in SO\left(  3,\mathbb{F}%
\right)  $ is a product
\[
\rho=\sigma_{v_{1}}\sigma_{v_{2}}%
\]
of two reflections in non-null vectors, and conversely every such product is a
rotation. The factorization is not unique.
\end{theorem}

The converse direction is immediate: a product of two elements of $O\left(
3\right)  $ each of determinant $-1$ lies in $SO\left(  3\right)  $. The
direct statement is proved in Section \ref{subsec:tworeflproof}, where the
factorization is constructed from the anchor of $\rho$ and its freedom is made precise.

\begin{theorem}
[Axis of a composition]If $v_{1}$ and $v_{2}$ are non-null and independent,
then the rotation $\sigma_{v_{1}}\sigma_{v_{2}}$ fixes every vector on the
line $\left[  v_{1}\times v_{2}\right]  $.
\end{theorem}

\begin{proof}
The vector $v_{1}\times v_{2}$ is perpendicular to both $v_{1}$ and $v_{2}$ by
the scalar triple product identity, so it is fixed by both reflections.
\end{proof}

\begin{example}
Let $v_{1}=\left(  1,2,3\right)  $ and $v_{2}=\left(  2,1,-1\right)  $, with
quadrances $14$ and $6$. Then
\[
\sigma_{v_{1}}=\frac{1}{7}\left(
\begin{array}
[c]{ccc}%
6 & -2 & -3\\
-2 & 3 & -6\\
-3 & -6 & -2
\end{array}
\right)  ,\qquad\sigma_{v_{2}}=\frac{1}{3}\left(
\begin{array}
[c]{ccc}%
-1 & -2 & 2\\
-2 & 2 & 1\\
2 & 1 & 2
\end{array}
\right)
\]
and
\[
\sigma_{v_{1}}\sigma_{v_{2}}=\frac{1}{21}\left(
\begin{array}
[c]{ccc}%
-8 & -19 & 4\\
-16 & 4 & -13\\
11 & -8 & -16
\end{array}
\right)  \in SO\left(  3\right)
\]
with fixed vector $v_{1}\times v_{2}=\left(  -5,7,-3\right)  $: indeed
$\left(  -5,7,-3\right)  \sigma_{v_{1}}\sigma_{v_{2}}=\left(  -5,7,-3\right)
$.
\end{example}

\section{The cap of an anchor}

\label{sec:cap}

\begin{definition}
The \textbf{cap} of an anchor $A$ is the matrix
\[
c\left(  A\right)  \equiv\left(  I+A\right)  \left(  I-A\right)  ^{-1}%
\]
whenever $I-A$ is invertible.
\end{definition}

This is a form of the classical Cayley transform \cite{Cayley1}. From the
characteristic polynomial of $A_{v}$ we get
\[
\det\left(  I-A_{v}\right)  =\det\left(  I+A_{v}\right)  =1+Q\left(  v\right)
\]
Thus the cap of $A_{v}$ is defined exactly when $Q\left(  v\right)  \neq-1$.
Over $\mathbb{Q}$, and over any ordered field, every anchor has a cap. Over a
finite field the quadric $Q=-1$ is excluded. This will fit naturally into the
projective picture.

The inverse of $I-A$ reduces to a quadratic polynomial in $A$:

\begin{lemma}
If $Q\equiv Q\left(  v\right)  \neq-1$ and $A\equiv A_{v}$ then
\[
\left(  I-A\right)  ^{-1}=I+\frac{A+A^{2}}{1+Q}.
\]

\end{lemma}

\begin{proof}
Using $A^{3}=-QA$ from the characteristic polynomial,
\[
\left(  I-A\right)  \left(  \left(  1+Q\right)  I+A+A^{2}\right)  =\left(
1+Q\right)  I+A+A^{2}-\left(  1+Q\right)  A-A^{2}-A^{3}=\left(  1+Q\right)
I.
\]

\end{proof}

\begin{theorem}
[Quadratic reduction]If $Q\equiv Q\left(  v\right)  \neq-1$ and $A\equiv
A_{v}$ then
\[
c\left(  A\right)  =I+\frac{2}{1+Q}\left(  A+A^{2}\right)  .
\]

\end{theorem}

\begin{proof}
By the lemma,
\[
c\left(  A\right)  =\left(  I+A\right)  \left(  I+\frac{A+A^{2}}{1+Q}\right)
=I+A+\frac{A+2A^{2}+A^{3}}{1+Q}=I+A+\frac{\left(  1-Q\right)  A+2A^{2}}%
{1+Q}=I+\frac{2\left(  A+A^{2}\right)  }{1+Q}.
\]

\end{proof}

In coordinates, with $v=\left(  t,r,s\right)  $ and $Q=t^{2}+r^{2}+s^{2}$:
\[
c\left(  A_{v}\right)  =\frac{1}{1+Q}\left(
\begin{array}
[c]{ccc}%
t^{2}-r^{2}-s^{2}+1 & 2\left(  s+rt\right)  & 2\left(  -r+st\right) \\
2\left(  -s+rt\right)  & -t^{2}+r^{2}-s^{2}+1 & 2\left(  t+rs\right) \\
2\left(  r+st\right)  & 2\left(  -t+rs\right)  & -t^{2}-r^{2}+s^{2}+1
\end{array}
\right)  .
\]

\begin{theorem}
[Caps are rotations]If $Q\left(  v\right)  \neq-1$ and $\rho\equiv c\left(
A_{v}\right)  $ then:

1. $\rho\in SO\left(  3\right)  $;

2. $v\rho=v$;

3. the characteristic polynomial of $\rho$ is
\[
\left(  X-1\right)  \left(  X^{2}-2\frac{1-Q}{1+Q}X+1\right)  ;
\]

4. $-1$ is not an eigenvalue of $\rho$, so no cap is a half turn;

5. the cap is injective: $c\left(  A\right)  $ determines $A$.
\end{theorem}

\begin{proof}
For 1: the four matrices $I+A$, $\left(  I-A\right)  ^{-1}$, $\left(
I+A\right)  ^{-1}$, $I-A$ are polynomials in $A$ by the lemma, hence commute,
and since $\left(  I+A\right)  ^{T}=I-A$,
\[
\rho\rho^{T}=\left(  I+A\right)  \left(  I-A\right)  ^{-1}\left(  I+A\right)
^{-1}\left(  I-A\right)  =I,
\]
while $\det\rho=\det\left(  I+A\right)  /\det\left(  I-A\right)  =1$. For 2:
$vA=0$ gives $v\left(  I+A\right)  =v$ and $v\left(  I-A\right)  ^{-1}=v$. For
3: by 1 the characteristic polynomial has the form $\left(  X-1\right)
\left(  X^{2}-\alpha X+1\right)  $ with $\alpha=\operatorname*{tr}\rho-1$, and
by quadratic reduction
\[
\operatorname*{tr}\rho=3+\frac{2}{1+Q}\left(  \operatorname*{tr}%
A+\operatorname*{tr}A^{2}\right)  =3+\frac{2\left(  0-2Q\right)  }{1+Q}%
=\frac{3-Q}{1+Q}%
\]
using $\operatorname*{tr}A^{2}=-2Q$ from the Isometry theorem. For 4:
evaluating the quadratic factor at $X=-1$ gives $2+2\frac{1-Q}{1+Q}=\frac
{4}{1+Q}\neq0$. For 5: the map $w\mapsto\left(  I+w\right)  \left(
I-w\right)  ^{-1}$ is inverted by $z\mapsto\left(  z-I\right)  \left(
z+I\right)  ^{-1}$, which is defined on $\rho$ by 4.
\end{proof}

\begin{example}
Let $v=\left(  4,1,7\right)  $, so $Q=66$ and $1+Q=67$. Then
\[
\rho=c\left(  A_{v}\right)  =\frac{1}{67}\left(
\begin{array}
[c]{ccc}%
-33 & 22 & 54\\
-6 & -63 & 22\\
58 & 6 & 33
\end{array}
\right)
\]
with $\left(  4,1,7\right)  \rho=\left(  4,1,7\right)  $ and characteristic
polynomial $\left(  X-1\right)  \left(  X^{2}+\frac{130}{67}X+1\right)  $.
\end{example}

\begin{example}
Over $\mathbb{F}_{5}$ the vector $v=\left(  2,0,0\right)  $ has $Q\left(
v\right)  =4=-1$, so $c\left(  A_{v}\right)  $ is not defined: the matrix
$I-A_{v}$ has determinant $0$. The quadric of such anchors is invisible over
$\mathbb{Q}$ but unavoidable over finite fields.
\end{example}

\begin{example}
A null anchor \emph{does} have a cap, and it is unipotent: if $Q\left(
v\right)  =0$ then $c\left(  A_{v}\right)  =I+2\left(  A_{v}+A_{v}^{2}\right)
$ with characteristic polynomial $\left(  X-1\right)  ^{3}$. Over
$\mathbb{F}_{5}$ with the null vector $v=\left(  1,2,0\right)  $ of Section
\ref{sec:vector},
\[
c\left(  A_{v}\right)  =\left(
\begin{array}
[c]{ccc}%
3 & 4 & 1\\
4 & 4 & 2\\
4 & 3 & 1
\end{array}
\right)
\]
is a rotation fixing $v$, all of whose eigenvalues are $1$, yet which is not
the identity. Such parabolic rotations are the analogues, inside the Euclidean
theory over $\mathbb{F}_{5}$, of the null rotations of relativistic geometry;
over $\mathbb{Q}$ they do not exist.
\end{example}

The cap misses every half turn. Over some fields it also misses the quadric
$Q=-1$ in its domain. These are features of the affine chart. Section
\ref{sec:projective} removes them by projectivization. We first finish the
affine theory.

\section{Half spreads}

\label{sec:halfspread}

\begin{definition}
The \textbf{half spread} of a rotation $\rho\in SO\left(  3\right)  $ is
\[
p\left(  \rho\right)  \equiv\frac{3-\operatorname*{tr}\rho}{4}.
\]

\end{definition}

\begin{lemma}
[Fixed direction]Every rotation $\rho\in SO\left(  3,\mathbb{F}\right)  $ has
$1$ as an eigenvalue.
\end{lemma}

\begin{proof}
Transposing, then using $\rho^{T}=\rho^{-1}$, $\rho^{-1}-I=\rho^{-1}\left(
I-\rho\right)  $ and $\det\rho^{-1}=1$,
\[
\det\left(  \rho-I\right)  =\det\left(  \rho^{T}-I\right)  =\det\left(
\rho^{-1}-I\right)  =\det\rho^{-1}\det\left(  I-\rho\right)  =\left(
-1\right)  ^{3}\det\left(  \rho-I\right)  .
\]
The characteristic is not two, so $\det\left(  \rho-I\right)  =0$.
\end{proof}

\begin{theorem}
[Half spread identities]If $\rho=c\left(  A_{v}\right)  $ with $Q\equiv
Q\left(  v\right)  \neq-1$, then $p\equiv p\left(  \rho\right)  $ satisfies
\[
p=\frac{Q}{1+Q},\qquad1-p=\frac{1}{1+Q},\qquad1-2p=\frac{1-Q}{1+Q},\qquad
p\left(  1-p\right)  =\frac{Q}{\left(  1+Q\right)  ^{2}}%
\]
and $p\neq1$, with the quadrance recovered as
\[
Q=\frac{p}{1-p}.
\]
The characteristic polynomial of any rotation $\rho$ is
\[
\left(  X-1\right)  \left(  X^{2}-2\left(  1-2p\left(  \rho\right)  \right)
X+1\right)  .
\]
If $\rho$ is a half turn then $p\left(  \rho\right)  =1$.
\end{theorem}

\begin{proof}
From Section \ref{sec:cap}, $\operatorname*{tr}c\left(  A_{v}\right)
=\frac{3-Q}{1+Q}$. Hence $p=\frac{Q}{1+Q}$, and the other displayed identities
follow immediately. The previous lemma gives the factor $X-1$ in the
characteristic polynomial. Since $\det\rho=1$, the remaining quadratic has
constant term $1$, so it is $X^{2}-\alpha X+1$. Its coefficient is
$\alpha=\operatorname*{tr}\rho-1=2-4p=2\left(  1-2p\right)  $. A half turn has
trace $-1$, and therefore $p=1$.
\end{proof}

Thus the half spread separates caps from half turns: every rotation with
$p\neq1$ has an anchor (Section \ref{sec:anchorrot}), and the quadrance of
that anchor is the \textbf{half twist} $p/\left(  1-p\right)  $. Over an
ordered field $p=\frac{Q}{1+Q}$ lies in the interval $\left[  0,1\right]  $;
over a finite field every value of $p$ occurs, since every element of a finite
field is a sum of three squares.

\begin{definition}
The \textbf{spread} of the rotation $\rho=c\left(  A_{v}\right)  $, or
$\rho=\rho_{\left[  v\right]  }$, is
\[
s\left(  \rho\right)  \equiv s\left(  w,w\rho\right)
\]
for any non-null vector $w$ perpendicular to $v$.
\end{definition}

\begin{theorem}
[Spread of a rotation]The spread is well defined, independent of the choice of
$w$, and
\[
s\left(  \rho\right)  =4p\left(  1-p\right)  \qquad\text{where}\qquad
p=p\left(  \rho\right)  .
\]

\end{theorem}

\begin{proof}
Let $\rho=c\left(  A_{v}\right)  $, $Q\equiv Q\left(  v\right)  $, and let $w$
be non-null with $w\cdot v=0$. Then $wA_{v}=v\times w$ and $wA_{v}^{2}=\left(
w\cdot v\right)  v-Qw=-Qw$, so by quadratic reduction
\[
w\rho=\frac{\left(  1-Q\right)  w+2\left(  v\times w\right)  }{1+Q}.
\]
Since $\left(  v\times w\right)  \cdot w=0$ and $Q\left(  w\rho\right)
=Q\left(  w\right)  $,
\[
s\left(  w,w\rho\right)  =1-\frac{\left(  w\cdot w\rho\right)  ^{2}}{Q\left(
w\right)  Q\left(  w\rho\right)  }=1-\frac{\left(  1-Q\right)  ^{2}}{\left(
1+Q\right)  ^{2}}=\frac{4Q}{\left(  1+Q\right)  ^{2}}=4p\left(  1-p\right)  .
\]
For a half turn, $w\rho=-w$ and $s\left(  w,-w\right)  =0=4\cdot1\cdot\left(
1-1\right)  $. Finally such a $w$ exists: the restriction of the dot product
to the plane perpendicular to a non-null $v$ is non-degenerate, and a
non-degenerate binary form represents non-zero values.
\end{proof}

The polynomial $S_{2}\left(  p\right)  \equiv4p\left(  1-p\right)  $ is the
second spread polynomial of rational trigonometry \cite{WildbergerDP}. It also
governs the squaring of a rotation, which is the rational form of the doubling
of angles.

\begin{theorem}
[Half spread of a square]For any rotation $\rho$ with half spread $p$,
\[
p\left(  \rho^{2}\right)  =4p\left(  1-p\right)  .
\]
In particular the half spread of $\rho^{2}$ is the spread of $\rho$.
\end{theorem}

\begin{proof}
By the half spread identities the characteristic polynomial of $\rho$ is
$\left(  X-1\right)  \left(  X^{2}-\alpha X+1\right)  =X^{3}-\left(
1+\alpha\right)  X^{2}+\left(  1+\alpha\right)  X-1$, so the trace $e_{1}$ of
$\rho$ and the sum $e_{2}$ of its principal $2\times2$ minors are both equal
to $1+\alpha=\operatorname*{tr}\rho=3-4p$. By Newton's identity
$\operatorname*{tr}\left(  \rho^{2}\right)  =e_{1}^{2}-2e_{2}$, valid for any
$3\times3$ matrix,
\[
\operatorname*{tr}\left(  \rho^{2}\right)  =\left(  3-4p\right)  ^{2}-2\left(
3-4p\right)  =3-16p+16p^{2}%
\]
and so $p\left(  \rho^{2}\right)  =\frac{3-\operatorname*{tr}\left(  \rho
^{2}\right)  }{4}=4p-4p^{2}$.
\end{proof}

Note that the spread does not determine the amount of rotation: the identity
and every half turn all have spread $0$. The half spread does better,
distinguishing the identity ($p=0$) from the half turns ($p=1$); though over a
field with non-zero null vectors even the half spread has degenerate
directions, as the parabolic rotations of Section \ref{sec:cap} show: they
satisfy $p=0$ without being the identity. Over $\mathbb{Q}$ no such degeneracy
occurs, and we will see in Sections \ref{sec:handedness} and
\ref{subsec:existence} that a rotation is completely determined by its axis,
its half spread, and one further bit of information, its handedness.

\begin{theorem}
[Spread of normals]For non-null vectors $v_{1}$ and $v_{2}$,
\[
p\left(  \sigma_{v_{1}}\sigma_{v_{2}}\right)  =s\left(  v_{1},v_{2}\right)  .
\]

\end{theorem}

\begin{proof}
Since $\operatorname*{tr}\left(  v^{T}v\right)  =Q\left(  v\right)  $ and
$\left(  v_{1}^{T}v_{1}\right)  \left(  v_{2}^{T}v_{2}\right)  =v_{1}%
^{T}\left(  v_{1}\cdot v_{2}\right)  v_{2}$ has trace $\left(  v_{1}\cdot
v_{2}\right)  ^{2}$,
\[
\operatorname*{tr}\left(  \sigma_{v_{1}}\sigma_{v_{2}}\right)  =3-2-2+\frac
{4\left(  v_{1}\cdot v_{2}\right)  ^{2}}{Q\left(  v_{1}\right)  Q\left(
v_{2}\right)  }=-1+4\left(  1-s\left(  v_{1},v_{2}\right)  \right)
\]
so $p=\frac{3-\operatorname*{tr}}{4}=s\left(  v_{1},v_{2}\right)  $.
\end{proof}

Classically, two reflections rotate through twice the angle between the
mirrors. Algebraically, the spread between the normals is exactly the half
spread of the product. In particular, perpendicular normals give a half turn.

\begin{example}
For $v_{1}=\left(  1,2,3\right)  $ and $v_{2}=\left(  2,1,-1\right)  $ of
Section \ref{sec:reflections}, $s\left(  v_{1},v_{2}\right)  =1-\frac{1}%
{84}=\frac{83}{84}$, and indeed the product computed there has trace
$\frac{-8+4-16}{21}=-\frac{20}{21}$, giving $p=\frac{1}{4}\left(  3+\frac
{20}{21}\right)  =\frac{83}{84}$.
\end{example}

\section{The anchor of a rotation}

\label{sec:anchorrot}

\begin{definition}
The \textbf{big Cayley transform} of a matrix $z$ is
\[
C\left(  z\right)  \equiv\left(  I-z\right)  \left(  I+z\right)  ^{-1}%
\]
whenever $I+z$ is invertible, and the \textbf{anchor} of a rotation $\rho$
with $p\left(  \rho\right)  \neq1$ is
\[
A\left(  \rho\right)  \equiv-C\left(  \rho\right)  =\left(  \rho-I\right)
\left(  \rho+I\right)  ^{-1}.
\]

\end{definition}

By the characteristic polynomial of Section \ref{sec:halfspread}, $-1$ is an
eigenvalue of $\rho$ precisely when the quadratic factor vanishes at $X=-1$,
that is when $4\left(  1-p\right)  =0$. So $\det\left(  I+\rho\right)  \neq0$
precisely when $p\left(  \rho\right)  \neq1$, and the anchor is defined
exactly there.

\begin{theorem}
[Anchor of a rotation]For a rotation $\rho$ with $p\equiv p\left(
\rho\right)  \neq1$:

1. $A\left(  \rho\right)  $ is antisymmetric, so $A\left(  \rho\right)  =A_{w}
$ for a unique vector $w$;

2. $c\left(  A\left(  \rho\right)  \right)  =\rho$ and $A\left(  c\left(
A\right)  \right)  =A$: the cap and the anchor are mutually inverse bijections
between $\left\{  A_{w}:Q\left(  w\right)  \neq-1\right\}  $ and $\left\{
\rho:p\left(  \rho\right)  \neq1\right\}  $;

3. $w\rho=w$: the rotation fixes its anchor vector;

4. $Q\left(  w\right)  =p/\left(  1-p\right)  $, the half twist of $\rho$;

5. writing $\rho^{as}\equiv\frac{1}{2}\left(  \rho-\rho^{T}\right)  $ for the
antisymmetric part,
\[
A\left(  \rho\right)  =\frac{2}{1+\operatorname*{tr}\rho}\rho^{as}.
\]

\end{theorem}

\begin{proof}
For 1: since $\rho^{T}=\rho^{-1}$,
\[
A\left(  \rho\right)  ^{T}=\left(  \rho^{-1}-I\right)  \left(  \rho
^{-1}+I\right)  ^{-1}=\left(  I-\rho\right)  \rho^{-1}\cdot\rho\left(
I+\rho\right)  ^{-1}=-A\left(  \rho\right)  .
\]
For 2: the maps $w\mapsto\left(  I+w\right)  \left(  I-w\right)  ^{-1}$ and
$z\mapsto\left(  z-I\right)  \left(  z+I\right)  ^{-1}$ are mutually inverse
wherever defined, all factors in sight being commuting polynomials in a single
matrix; part 4 of the theorem that caps are rotations shows the domains match.
For 5: write $\rho=c\left(  A_{w}\right)  =I+\frac{2}{1+Q}\left(  A_{w}%
+A_{w}^{2}\right)  $ with $Q=Q\left(  w\right)  $; the term $A_{w}^{2}%
=w^{T}w-QI$ is symmetric, so
\[
\rho^{as}=\frac{2}{1+Q}A_{w},\qquad1+\operatorname*{tr}\rho=1+\frac{3-Q}%
{1+Q}=\frac{4}{1+Q},
\]
and dividing gives the formula. Then 3 follows from part 2 of the theorem that
caps are rotations, and 4 from the half spread identities.
\end{proof}

Part 5 is computationally useful. For a rotation which is not a half turn, the
anchor is obtained by antisymmetrization and one scalar division. No matrix
inversion is required. The cap then recovers the rotation, so the anchor is a
complete invariant on this affine chart.

\begin{example}
For the rotation $\rho=\frac{1}{67}\left(
\begin{array}
[c]{ccc}%
-33 & 22 & 54\\
-6 & -63 & 22\\
58 & 6 & 33
\end{array}
\right)  $ of Section \ref{sec:cap}, $\operatorname*{tr}\rho=-\frac{63}{67}$
and $1+\operatorname*{tr}\rho=\frac{4}{67}$, while
\[
\rho^{as}=\frac{1}{67}\left(
\begin{array}
[c]{ccc}%
0 & 14 & -2\\
-14 & 0 & 8\\
2 & -8 & 0
\end{array}
\right)  ,\qquad A\left(  \rho\right)  =\frac{67}{2}\rho^{as}=\left(
\begin{array}
[c]{ccc}%
0 & 7 & -1\\
-7 & 0 & 4\\
1 & -4 & 0
\end{array}
\right)  =A_{\left(  4,1,7\right)  }%
\]
recovering the anchor vector $\left(  4,1,7\right)  $ exactly.
\end{example}

\subsection{The anchor of a product of two reflections}

\label{subsec:tworefl}

\begin{theorem}
[Anchor of two reflections]If $v_{1}$ and $v_{2}$ are non-null with $d\equiv
v_{1}\cdot v_{2}\neq0$, then
\[
A\left(  \sigma_{v_{1}}\sigma_{v_{2}}\right)  =\frac{v_{1}^{T}v_{2}-v_{2}%
^{T}v_{1}}{v_{1}\cdot v_{2}}=\frac{1}{d}A_{v_{1}\times v_{2}}%
\]
which depends only on the lines $\left[  v_{1}\right]  $ and $\left[
v_{2}\right]  $, and has quadrance $s/\left(  1-s\right)  $ where $s=s\left(
v_{1},v_{2}\right)  $.
\end{theorem}

\begin{proof}
Write $Q_{1}\equiv Q\left(  v_{1}\right)  $ and $Q_{2}\equiv Q\left(
v_{2}\right)  $. Expanding $\rho\equiv\sigma_{v_{1}}\sigma_{v_{2}}$, the terms
$v_{1}^{T}v_{1}$ and $v_{2}^{T}v_{2}$ are symmetric, and the remaining term is
$\frac{4d}{Q_{1}Q_{2}}v_{1}^{T}v_{2}$, so by part 2 of the corollary of
Section \ref{sec:anchors}
\[
\rho^{as}=\frac{2d}{Q_{1}Q_{2}}\left(  v_{1}^{T}v_{2}-v_{2}^{T}v_{1}\right)
=\frac{2d}{Q_{1}Q_{2}}A_{v_{1}\times v_{2}},
\]
while by the spread of normals theorem $1+\operatorname*{tr}\rho=4\left(
1-s\right)  =\frac{4d^{2}}{Q_{1}Q_{2}}$. The formula follows from part 5 of
the anchor of a rotation theorem, the line dependence is visible since scaling
$v_{1}$ or $v_{2}$ scales numerator and denominator equally, and the quadrance
is
\[
\frac{Q\left(  v_{1}\times v_{2}\right)  }{d^{2}}=\frac{Q_{1}Q_{2}-d^{2}%
}{d^{2}}=\frac{s}{1-s}%
\]
by the Lagrange identity.
\end{proof}

The excluded case $d=0$ is exactly right: perpendicular mirrors compose to a
half turn ($s=1$, $p=1$), which has no anchor.

\begin{example}
For $v_{1}=\left(  1,2,3\right)  $ and $v_{2}=\left(  2,1,-1\right)  $ of
Sections \ref{sec:reflections} and \ref{sec:halfspread}, $d=1$ and $A\left(
\sigma_{v_{1}}\sigma_{v_{2}}\right)  =A_{\left(  -5,7,-3\right)  }$ with
quadrance $25+49+9=83=\frac{83/84}{1/84}$, confirming the half twist.
\end{example}

\subsection{Proof of the two reflections theorem}

\label{subsec:tworeflproof}

We now prove the two reflections theorem of Section \ref{sec:reflections}, in
the following sharper form: if $\rho\neq I$, the first mirror line may be
chosen freely among the non-null lines perpendicular to the anchor vector of
$\rho$, or to the axis of $\rho$ when $\rho$ is a half turn, and the second
mirror line is then determined.

\begin{proof}
The identity is $\sigma_{v}\sigma_{v}$ for any non-null $v$. In every case the
second mirror is determined by the first, since $\sigma_{v_{1}}\sigma_{v_{2}%
}=\rho$ forces $\sigma_{v_{2}}=\sigma_{v_{1}}\rho$, and a reflection
determines its line by part 2 of the reflections theorem.

If $\rho$ is a half turn $\rho_{\left[  v\right]  }$, choose any non-null
$v_{1}$ in the plane $v^{\perp}$, and let $v_{2}$ span the line of $v^{\perp}$
perpendicular to $v_{1}$. The restriction of the dot product to $v^{\perp}$ is
non-degenerate, so $v_{2}$ is non-null: otherwise it would be perpendicular to
all of $v^{\perp}$. Now $\sigma_{v_{1}}\sigma_{v_{2}}$ negates $v_{1}$ and
$v_{2}$, hence every vector of $v^{\perp}$, and fixes $v$, which is
perpendicular to both mirrors; by the uniqueness in the half turns theorem it
equals $\rho_{\left[  v\right]  }$.

Otherwise $\rho=c\left(  A_{w}\right)  $ with $Q\equiv Q\left(  w\right)
\neq-1$ and $w\neq0$. Choose any non-null $v_{1}$ with $v_{1}\cdot w=0$, and
set
\[
v_{2}\equiv v_{1}\left(  I+A_{w}\right)  =v_{1}+w\times v_{1}.
\]
Then $v_{1}\cdot v_{2}=Q\left(  v_{1}\right)  \neq0$ since $w\times v_{1}\perp
v_{1}$; and $Q\left(  v_{2}\right)  =Q\left(  v_{1}\right)  +Q\left(  w\times
v_{1}\right)  =Q\left(  v_{1}\right)  \left(  1+Q\right)  \neq0$ by the
Lagrange identity, so $v_{2}$ is non-null; and
\[
v_{1}\times v_{2}=v_{1}\times\left(  w\times v_{1}\right)  =wQ\left(
v_{1}\right)  -v_{1}\left(  w\cdot v_{1}\right)  =Q\left(  v_{1}\right)  w
\]
by the vector triple product identity. Hence by the anchor of two reflections
theorem $A\left(  \sigma_{v_{1}}\sigma_{v_{2}}\right)  =\frac{1}{Q\left(
v_{1}\right)  }A_{Q\left(  v_{1}\right)  w}=A_{w}$, and since the anchor is a
complete invariant, $\sigma_{v_{1}}\sigma_{v_{2}}=\rho$.
\end{proof}

\section{Orientation and handedness}

\label{sec:handedness}

A rotation and its inverse have the same axis and the same half spread. Their
anchors have opposite signs:
\[
A\left(  \rho^{-1}\right)  =A\left(  \rho^{T}\right)  =-A\left(  \rho\right)
.
\]
Thus the anchor also records a sense of rotation along the axis. We now
express this by a determinant.

\begin{theorem}
[Orientation determinant]Let $\rho=c\left(  A_{v}\right)  $ with $Q\equiv
Q\left(  v\right)  \neq-1$, and let $w\perp v$. Then
\[
\det\left(
\begin{array}
[c]{c}%
v\\
w\\
w\rho
\end{array}
\right)  =2p\left(  1-p\right)  \left(  1+Q\right)  Q\left(  w\right)
=\frac{2Q}{1+Q}Q\left(  w\right)  ,
\]
where $p=p\left(  \rho\right)  $.
\end{theorem}

\begin{proof}
For $w\perp v$, the spread calculation gives
\[
w\rho=\frac{\left(  1-Q\right)  w+2\left(  v\times w\right)  }{1+Q}.
\]
The first term contributes zero to the determinant, so
\[
\det\left(
\begin{array}
[c]{c}%
v\\
w\\
w\rho
\end{array}
\right)  =\frac{2}{1+Q}\det\left(
\begin{array}
[c]{c}%
v\\
w\\
v\times w
\end{array}
\right)  =\frac{2}{1+Q}Q\left(  v\times w\right)  .
\]
Since $v\cdot w=0$, the Lagrange identity gives $Q\left(  v\times w\right)
=QQ\left(  w\right)  $. The half spread identities give the other form.
\end{proof}

\begin{corollary}
[Orientation test]Over an ordered field, if $v\neq0$, $w\neq0$ and $w\perp v$,
then
\[
\det\left(
\begin{array}
[c]{c}%
v\\
w\\
w\rho
\end{array}
\right)  >0 \qquad\text{for}\qquad\rho=c\left(  A_{v}\right)  .
\]
With the first row $v$ kept fixed, the inverse rotation $c\left(
A_{-v}\right)  $ gives a negative determinant. Thus the two anchor vectors on
a non-null axis distinguish a rotation from its inverse.
\end{corollary}

\begin{proof}
Over an ordered field $Q\left(  v\right)  >0$ and $Q\left(  w\right)  >0$, so
the determinant is positive. The theorem applied to the anchor vector $-v$
shows that the frame $-v,w,wc\left(  A_{-v}\right)  $ has positive
determinant, so the frame $v,w,wc\left(  A_{-v}\right)  $ has negative determinant.
\end{proof}

The orientation convention is already present in our chosen cross product, and
hence in the sign used to define $A_{v}$. The theorem does not choose that
convention. Rather, once the convention is fixed, it replaces the usual
right-hand mnemonic by an algebraic determinant test.

\begin{example}
For $v=\left(  4,1,7\right)  $ and $w=\left(  1,3,-1\right)  $ we have
$Q\left(  v\right)  =66$, $Q\left(  w\right)  =11$ and $v\cdot w=0$.
Therefore
\[
\det\left(
\begin{array}
[c]{c}%
v\\
w\\
w\rho
\end{array}
\right)  =\frac{2\cdot66}{67}\cdot11=\frac{1452}{67}>0.
\]
For the inverse rotation $c\left(  A_{-v}\right)  $, with the same first row
$v$, the determinant has the opposite sign.
\end{example}

\begin{example}
Over $\mathbb{F}_{5}$ let $v=\left(  1,2,0\right)  $ be null and
$\rho=c\left(  A_{v}\right)  $. Then the determinant above is $0$ for every
$w\perp v$, although $c\left(  A_{v}\right)  $ and $c\left(  A_{-v}\right)  $
are distinct inverse parabolic rotations. A null axis therefore behaves
differently: the axis and half spread do not reduce the possibilities to one
inverse pair. The full anchor still records the missing parameter.
\end{example}

Over an anisotropic ordered field such as $\mathbb{Q}$, a non-identity,
non-half-turn rotation is therefore determined by its axis, its half spread
and its orientation choice. Over fields with null axes, the anchor is the
safer invariant.

\section{The anchor product}

\label{sec:product}

Rotations compose; we now compute the composition on anchors. Rotations act on
row vectors from the right, so $\rho_{1}\rho_{2}$ performs $\rho_{1}$ first.

\begin{definition}
For vectors $v$ and $u$ with $v\cdot u\neq1$, the \textbf{anchor product} is
\[
v\otimes u\equiv\frac{v+u-v\times u}{1-v\cdot u}%
\]
and correspondingly for anchors, using the anchor form of Section
\ref{sec:anchors},
\[
A\otimes B\equiv\frac{A+B+\left(  AB-BA\right)  }{1-A\cdot B}%
\]
so that $A_{v}\otimes A_{u}=A_{v\otimes u}$, by part 2 of the corollary of
Section \ref{sec:anchors}.
\end{definition}

\begin{lemma}
[Quadrance of an anchor product]For any vectors $v$ and $u$,
\[
\left(  1-v\cdot u\right)  ^{2}+Q\left(  v+u-v\times u\right)  =\left(
1+Q\left(  v\right)  \right)  \left(  1+Q\left(  u\right)  \right)  .
\]
Consequently if $v\cdot u\neq1$ then $1+Q\left(  v\otimes u\right)
=\frac{\left(  1+Q\left(  v\right)  \right)  \left(  1+Q\left(  u\right)
\right)  }{\left(  1-v\cdot u\right)  ^{2}}$.
\end{lemma}

\begin{proof}
Write $d\equiv v\cdot u$. Since $v\times u$ is perpendicular to $v$ and $u$,
\[
Q\left(  v+u-v\times u\right)  =Q\left(  v\right)  +Q\left(  u\right)
+2d+Q\left(  v\times u\right)  =Q\left(  v\right)  +Q\left(  u\right)
+2d+Q\left(  v\right)  Q\left(  u\right)  -d^{2}%
\]
by the Lagrange identity, and adding $\left(  1-d\right)  ^{2}=1-2d+d^{2}$
gives $1+Q\left(  v\right)  +Q\left(  u\right)  +Q\left(  v\right)  Q\left(
u\right)  $.
\end{proof}

So if the caps of $A_{v}$ and $A_{u}$ are defined and $v\cdot u\neq1$, the cap
of $A_{v\otimes u}$ is also defined.

\begin{theorem}
[Composition]If $Q\left(  v\right)  \neq-1$, $Q\left(  u\right)  \neq-1$ and
$v\cdot u\neq1$, then
\[
c\left(  A_{v}\right)  c\left(  A_{u}\right)  =c\left(  A_{v\otimes u}\right)
.
\]

\end{theorem}

\begin{proof}
Write $\rho_{1}\equiv c\left(  A_{v}\right)  $, $\rho_{2}\equiv c\left(
A_{u}\right)  $, $d\equiv v\cdot u$ and $m\equiv v\times u$. We first treat
the case where $m$ is non-null, using reflections, and then use the vanishing
lemma for the general case.

Suppose $Q\left(  m\right)  \neq0$, and set
\[
a\equiv m\left(  I-A_{v}\right)  =m-v\times m,\qquad b\equiv m\left(
I+A_{u}\right)  =m+u\times m.
\]
Since $m\perp v$ and $m\perp u$, the construction of Section
\ref{subsec:tworeflproof}, applied to $\rho_{1}^{-1}=c\left(  A_{-v}\right)  $
with first mirror $m$, gives $\sigma_{m}\sigma_{a}=\rho_{1}^{-1}$, that is
$\rho_{1}=\sigma_{a}\sigma_{m}$; applied to $\rho_{2}$ with first mirror $m$
it gives $\rho_{2}=\sigma_{m}\sigma_{b}$. (The mirrors are non-null: by the
Lagrange identity $Q\left(  a\right)  =Q\left(  m\right)  \left(  1+Q\left(
v\right)  \right)  $ and $Q\left(  b\right)  =Q\left(  m\right)  \left(
1+Q\left(  u\right)  \right)  $, all factors non-zero.) The shared middle
mirror now cancels:
\[
\rho_{1}\rho_{2}=\sigma_{a}\sigma_{m}\sigma_{m}\sigma_{b}=\sigma_{a}\sigma
_{b}.
\]
By Binet--Cauchy, using $v\cdot m=u\cdot m=0$,
\[
a\cdot b=Q\left(  m\right)  -\left(  v\times m\right)  \cdot\left(  u\times
m\right)  =Q\left(  m\right)  -dQ\left(  m\right)  =\left(  1-d\right)
Q\left(  m\right)  \neq0,
\]
so the anchor of two reflections theorem applies. By the vector triple product
identity, $m\times\left(  u\times m\right)  =uQ\left(  m\right)  $ and
$m\times\left(  v\times m\right)  =vQ\left(  m\right)  $, while
\[
\left(  v\times m\right)  \times\left(  u\times m\right)  =-\left(
v\cdot\left(  m\times u\right)  \right)  m=Q\left(  m\right)  m
\]
since $\left(  m\times u\right)  \cdot v=\det\left(  m,u,v\right)  =\left(
u\times v\right)  \cdot m=-Q\left(  m\right)  $. Hence
\[
a\times b=vQ\left(  m\right)  +uQ\left(  m\right)  -Q\left(  m\right)
m=Q\left(  m\right)  \left(  v+u-v\times u\right)
\]
and therefore
\[
A\left(  \rho_{1}\rho_{2}\right)  =\frac{1}{a\cdot b}A_{a\times b}%
=A_{\frac{v+u-v\times u}{1-d}}=A_{v\otimes u}.
\]
Since the anchor is a complete invariant, $\rho_{1}\rho_{2}=c\left(
A_{v\otimes u}\right)  $.

For the general case write $n\equiv v+u-v\times u$, so that $v\otimes
u=\frac{1}{1-d}n$. By quadratic reduction and the lemma,
\[
\left(  1+Q\left(  v\right)  \right)  \left(  1+Q\left(  u\right)  \right)
c\left(  A_{v\otimes u}\right)  =\left(  1+Q\left(  v\right)  \right)  \left(
1+Q\left(  u\right)  \right)  I+2\left(  \left(  1-d\right)  A_{n}+A_{n}%
^{2}\right)  ,
\]
while
\[
\left(  1+Q\left(  v\right)  \right)  \left(  1+Q\left(  u\right)  \right)
c\left(  A_{v}\right)  c\left(  A_{u}\right)  =\left(  \left(  1+Q\left(
v\right)  \right)  I+2\left(  A_{v}+A_{v}^{2}\right)  \right)  \left(  \left(
1+Q\left(  u\right)  \right)  I+2\left(  A_{u}+A_{u}^{2}\right)  \right)  .
\]
The difference $P$ of the two right hand sides is a matrix of polynomials with
integer coefficients in the six coordinates of $v$ and $u$, and the theorem
asserts precisely that $P=0$. Over $\mathbb{Q}$, where $1+Q\left(  v\right)  $
and $1+Q\left(  u\right)  $ never vanish, the first part of the proof shows
that $P$ vanishes at every rational point where $h\equiv Q\left(  v\times
u\right)  \left(  1-v\cdot u\right)  $ does not vanish, and $h$ is not the
zero polynomial. By the vanishing lemma of Section \ref{sec:vector}, $P$ is
the zero polynomial, so $P=0$ over every field.
\end{proof}

\begin{example}
Let $v=\left(  4,1,5\right)  $ and $u=\left(  -3,4,2\right)  $, so $d=2$ and
$v\times u=\left(  -18,-23,19\right)  $. Then
\[
v\otimes u=\frac{\left(  1,5,7\right)  -\left(  -18,-23,19\right)  }%
{1-2}=\left(  -19,-28,12\right)
\]
so the product of the rotations with anchor vectors $\left(  4,1,5\right)  $
and $\left(  -3,4,2\right)  $, of half spreads $\frac{42}{43}$ and $\frac
{29}{30}$, is the rotation with anchor vector $\left(  -19,-28,12\right)  $,
of half spread $\frac{1289}{1290}$---one line of vector arithmetic, in place
of a product of two $3\times3$ matrices followed by an axis extraction. As the
lemma predicts, $1+Q\left(  -19,-28,12\right)  =1290=43\cdot30$.
\end{example}

\begin{corollary}
[Half turn criterion]For $Q\left(  v\right)  ,Q\left(  u\right)  \neq-1$, the
product $c\left(  A_{v}\right)  c\left(  A_{u}\right)  $ is a half turn
exactly when $v\cdot u=1$, and in that case it is the half turn about $\left[
v+u-v\times u\right]  $.
\end{corollary}

\begin{proof}
If $v\cdot u\neq1$ the product is a cap by the composition theorem, so $-1$ is
not an eigenvalue, while every half turn negates a non-zero plane; so the
product is not a half turn. If $d\equiv v\cdot u=1$, write $n\equiv
v+u-v\times u$. The quadrance of an anchor product lemma gives $Q\left(
n\right)  =\left(  1+Q\left(  v\right)  \right)  \left(  1+Q\left(  u\right)
\right)  \neq0$, and the polynomial identity $P=0$ from the proof of the
composition theorem, divided by this quantity, reads
\[
c\left(  A_{v}\right)  c\left(  A_{u}\right)  =I+\frac{2A_{n}^{2}}{Q\left(
n\right)  }=-I+\frac{2}{Q\left(  n\right)  }n^{T}n=\rho_{\left[  n\right]  },
\]
using $A_{n}^{2}=n^{T}n-Q\left(  n\right)  I$.
\end{proof}

\begin{corollary}
[Tangent addition]For a fixed non-zero vector $a$ with $Q\equiv Q\left(
a\right)  $, the caps $c\left(  xA_{a}\right)  $ for $x$ in $\mathbb{F}$
compose by
\[
c\left(  xA_{a}\right)  c\left(  yA_{a}\right)  =c\left(  zA_{a}\right)
,\qquad z=\frac{x+y}{1-Qxy},
\]
whenever the caps on the left are defined and $Qxy\neq1$: the one-parameter
family through a given rotation composes by the rational addition law with
modulus $Q$.
\end{corollary}

\begin{proof}
For $v=xa$ and $u=ya$ we have $v\times u=0$ and $v\cdot u=Qxy$, so $v\otimes
u=\frac{x+y}{1-Qxy}a$.
\end{proof}

\begin{example}
Take $a=\left(  1,0,0\right)  $, so $Q=1$. By the coordinate form of the cap,
$c\left(  xA_{a}\right)  $ fixes $a$ and acts on the last two coordinates by
the block $\frac{1}{1+x^{2}}\left(
\begin{array}
[c]{cc}%
1-x^{2} & 2x\\
-2x & 1-x^{2}%
\end{array}
\right)  $. For $x=\frac{1}{2}$ this is $\left(
\begin{array}
[c]{cc}%
\frac{3}{5} & \frac{4}{5}\\
-\frac{4}{5} & \frac{3}{5}%
\end{array}
\right)  $, the $3$--$4$--$5$ rotation, which reappears in Section
\ref{sec:obstruction}. Its square has $z=\frac{1}{1-\frac{1}{4}}=\frac{4}{3}$
and block $\left(
\begin{array}
[c]{cc}%
-\frac{7}{25} & \frac{24}{25}\\
-\frac{24}{25} & -\frac{7}{25}%
\end{array}
\right)  $, the $7$--$24$--$25$ rotation. The half spreads are $\frac{1}{5}$
and $\frac{16}{25}=4\cdot\frac{1}{5}\cdot\frac{4}{5}$, as the half spread of a
square theorem requires.
\end{example}

\begin{remark}
[Opposite product]The companion operation $v\otimes^{op}u\equiv\frac
{v+u+v\times u}{1-v\cdot u}$ satisfies $v\otimes^{op}u=u\otimes v$, so by the
composition theorem it corresponds to composing the rotations in the opposite
order: $c\left(  A_{u}\right)  c\left(  A_{v}\right)  =c\left(  A_{v\otimes
^{op}u}\right)  $.
\end{remark}

\begin{theorem}
[Conditional associativity]The anchor product is associative wherever all
products occurring are defined: if $v\otimes u$, $\left(  v\otimes u\right)
\otimes w$, $u\otimes w$ and $v\otimes\left(  u\otimes w\right)  $ all exist,
and the caps of $A_{v}$, $A_{u}$ and $A_{w}$ are defined, then
\[
\left(  v\otimes u\right)  \otimes w=v\otimes\left(  u\otimes w\right)  .
\]
It is genuinely partial: one side may exist while the other does not.
\end{theorem}

\begin{proof}
When all four products exist, both sides are anchor vectors of the single
rotation $c\left(  A_{v}\right)  c\left(  A_{u}\right)  c\left(  A_{w}\right)
$ by the composition theorem, and anchors are unique. For the partiality, take
$v$ and $u$ with $v\cdot u=1$ and $Q\left(  u\right)  \neq-1$, and $w=-u$:
then $u\otimes w=0$ and $v\otimes\left(  u\otimes w\right)  =v$ exists, while
$v\otimes u$ does not.
\end{proof}

The failure of totality is not a blemish to be excused but a signpost: the
anchor product is the group law of $SO\left(  3\right)  $ seen through a chart
that misses the half turns, and every defect of the product is the shadow of
that missing locus.

\section{Four breakdowns of the affine theory}

\label{sec:breakdowns}

The theory so far parametrizes rotations by anchors: a rotation is $c\left(
A_{v}\right)  $, computations on rotations become vector arithmetic on the
anchor vectors $v$, and the dictionary is complete except at four points,
which we now exhibit in their sharpest forms. Over $\mathbb{Q}$ only the first
three are visible.

\textbf{First breakdown: half turns have no anchors.} The cap misses exactly
the rotations with $p=1$ (Sections \ref{sec:cap} and \ref{sec:anchorrot}).
These missing rotations form a family parametrized by the non-null lines of
$\mathbb{F}^{3}$---a projective plane, with the null conic removed when the
field has null vectors.

\textbf{Second breakdown: the anchor product has a forbidden locus.} The
product $v\otimes u$ fails exactly when $v\cdot u=1$, and by the half turn
criterion of Section \ref{sec:product} this is no accident of the formula: the
composed rotation \emph{is} a half turn, so there is no anchor for the product
to be.

\begin{example}
Let $v_{1}=\left(  4,1,7\right)  $ and $v_{4}=\left(  -2,2,1\right)  $, so
that $v_{1}\cdot v_{4}=-8+2+7=1$. The rotations $\rho_{1}=c\left(  A_{v_{1}%
}\right)  $ and $\rho_{4}=c\left(  A_{v_{4}}\right)  $ are unexceptional, with
half spreads $\frac{66}{67}$ and $\frac{9}{10}$, yet their product
\[
\rho_{5}\equiv\rho_{1}\rho_{4}=\left(
\begin{array}
[c]{ccc}%
-\frac{22}{67} & \frac{63}{67} & -\frac{6}{67}\\
\frac{63}{67} & \frac{106}{335} & -\frac{42}{335}\\
-\frac{6}{67} & -\frac{42}{335} & -\frac{331}{335}%
\end{array}
\right)
\]
has characteristic polynomial $\left(  X-1\right)  \left(  X+1\right)  ^{2}$:
a half turn. The numerator of the anchor product nevertheless survives the
death of its denominator, and delivers the axis:
\[
v_{1}+v_{4}-v_{1}\times v_{4}=\left(  2,3,8\right)  -\left(
-13,-18,10\right)  =\left(  15,21,-2\right)
\]
and indeed $\rho_{5}=\rho_{\left[  \left(  15,21,-2\right)  \right]  }$, the
half turn about $\left(  15,21,-2\right)  $.
\end{example}

The same example shows the projective repair. Introduce a parameter and
consider the anchors $\frac{1}{x}A_{\left(  15,21,-2\right)  }$ for $x\neq0$:
by quadratic reduction, with $Q=Q\left(  15,21,-2\right)  =670$,
\[
f\left(  x\right)  \equiv c\left(  \tfrac{1}{x}A\right)  =I+\frac{2\left(
xA+A^{2}\right)  }{x^{2}+Q},\qquad A\equiv A_{\left(  15,21,-2\right)  },
\]
and the right side is defined at $x=0$:
\[
f\left(  0\right)  =I+\frac{2}{670}A^{2}=-I+\frac{2}{670}\left(
15,21,-2\right)  ^{T}\left(  15,21,-2\right)  =\rho_{5}.
\]
No limit is taken and none is needed: the substitution $x=0$ is field
arithmetic. What the affine chart parametrizes by the anchor vector $\frac
{1}{x}\left(  15,21,-2\right)  $, which loses meaning at $x=0$, the pair
$\left(  x:\left(  15,21,-2\right)  \right)  $ parametrizes uniformly---the
half turn is the point where the \emph{proportion} is $\left(  0:\left(
15,21,-2\right)  \right)  $, an \textbf{anchor at infinity}.

\textbf{Third breakdown: associativity is conditional.} By Section
\ref{sec:product} the anchor product is associative only where defined, and a
triple product can exist with one bracketing and not the other. The group
$SO\left(  3\right)  $ is associative; the defect belongs entirely to the parametrization.

\textbf{Fourth breakdown: an excluded quadric of anchors.} Over a field in
which $Q\left(  v\right)  =-1$ is solvable---every finite field of odd
characteristic, since every element there is a sum of three squares---the
anchors $A_{v}$ with $Q\left(  v\right)  =-1$ have no cap (Section
\ref{sec:cap}) and correspond to no rotation at all. Over $\mathbb{Q}$, and
over any ordered field, this quadric is empty, which is why only three
breakdowns are visible rationally; in the relativistic theory of
\cite{WildbergerRelativistic} it is rational and unavoidable.

The four breakdowns share a single cause and a single cure. The anchor vector
$v$ is the affine chart $x=1$ of a projective object, the proportion $\left(
x:v\right)  =\left(  x:t:r:s\right)  $; the half turns are its points at
infinity; the forbidden locus $v\cdot u=1$ is where a product lands at
infinity; conditional associativity is what associativity looks like through a
chart that cannot see infinity; and the excluded quadric is the affine trace,
at $x=1$, of the quadric of proportions with $x^{2}+Q\left(  v\right)  =0$. In
the next section we abandon the chart.

\section{Quaternions and the projective rotation group}

\label{sec:projective}

\begin{definition}
A \textbf{proportion} is a non-zero vector $\left(  x,v\right)  =\left(
x,t,r,s\right)  \in\mathbb{F}^{4}$ taken up to multiplication by non-zero
scalars, written $\left(  x:v\right)  =\left(  x:t:r:s\right)  $; the space of
proportions is the projective space $P^{3}\left(  \mathbb{F}\right)  $. The
\textbf{quadrance} of a proportion is the square class of
\[
N\left(  x,v\right)  \equiv x^{2}+Q\left(  v\right)  =x^{2}+t^{2}+r^{2}%
+s^{2},
\]
and the proportion is \textbf{null} exactly when $N\left(  x,v\right)  =0$.
\end{definition}

Over $\mathbb{Q}$, or any ordered field, there are no null proportions.

\begin{definition}
The \textbf{rotation of a non-null proportion} is
\[
\rho\left(  x:v\right)  \equiv I+\frac{2\left(  xA_{v}+A_{v}^{2}\right)
}{x^{2}+Q\left(  v\right)  }.
\]

\end{definition}

This is well defined: replacing $\left(  x,v\right)  $ by $\left(  \lambda
x,\lambda v\right)  $ multiplies numerator and denominator by $\lambda^{2}$.
On the chart $x\neq0$, normalizing to $x=1$, it is the cap: $\rho\left(
1:v\right)  =c\left(  A_{v}\right)  $ by quadratic reduction. At infinity it
is the half turn: for $v$ non-null
\[
\rho\left(  0:v\right)  =I+\frac{2A_{v}^{2}}{Q\left(  v\right)  }=-I+\frac
{2}{Q\left(  v\right)  }v^{T}v=\rho_{\left[  v\right]  }.
\]
Moreover, by the quadrance of an anchor product lemma, the polynomial identity
$P=0$ established in the proof of the composition theorem reads
\[
c\left(  A_{v}\right)  c\left(  A_{u}\right)  =\rho\left(  1-v\cdot
u:v+u-v\times u\right)
\]
for all $v,u$ with $Q\left(  v\right)  ,Q\left(  u\right)  \neq-1$, with no
restriction on $v\cdot u$: when $v\cdot u=1$ the right side is the half turn
about $v+u-v\times u$, exactly as in the example of Section
\ref{sec:breakdowns}.

\begin{theorem}
[Half spread of a proportion]For a non-null proportion $\left(  x:v\right)  $
with $N\equiv N\left(  x,v\right)  $,
\[
p\left(  \rho\left(  x:v\right)  \right)  =\frac{Q\left(  v\right)  }%
{N},\qquad1-p\left(  \rho\left(  x:v\right)  \right)  =\frac{x^{2}}{N},
\]
and $\rho\left(  x:-v\right)  =\rho\left(  x:v\right)  ^{T}=\rho\left(
x:v\right)  ^{-1}$.
\end{theorem}

\begin{proof}
Since $\operatorname*{tr}A_{v}=0$ and $\operatorname*{tr}A_{v}^{2}=-2Q\left(
v\right)  $ by the Isometry theorem, $\operatorname*{tr}\rho\left(
x:v\right)  =3-\frac{4Q\left(  v\right)  }{N}$, so $p=\frac{Q\left(  v\right)
}{N}$ and $1-p=\frac{N-Q\left(  v\right)  }{N}=\frac{x^{2}}{N}$. Replacing $v$
by $-v$ replaces $A_{v}$ by $A_{-v}=-A_{v}=A_{v}^{T}$ and leaves $A_{v}^{2}$
and $N$ unchanged, which transposes $\rho\left(  x:v\right)  $; and the
transpose of a rotation is its inverse.
\end{proof}

Thus the scalar $x$ and the vector $v$ of a proportion divide the quadrance
$N$ between them, $x^{2}$ carrying the part $1-p$ and $Q\left(  v\right)  $
the part $p$; and negating the vector part inverts the rotation, as negating
the anchor did in Section \ref{sec:handedness}.

\subsection{The quaternion algebra}

\label{subsec:quatalg}

The projective product comes from a four dimensional associative algebra.

\begin{definition}
A \textbf{quaternion} over $\mathbb{F}$ is a vector $\alpha=\left(
x,v\right)  =\left(  x,t,r,s\right)  \in\mathbb{F}^{4}$, with \textbf{scalar
part} $x$ and \textbf{vector part} $v$; it is \textbf{pure} when $x=0$, and we
identify a vector $w\in\mathbb{F}^{3}$ with the pure quaternion $\left(
0,w\right)  $ and a scalar $x\in\mathbb{F}$ with $\left(  x,0\right)  $. The
\textbf{quaternion product} of $\alpha=\left(  x,v\right)  $ and
$\beta=\left(  y,u\right)  $ is
\[
\alpha\otimes\beta\equiv\left(  xy-v\cdot u,\;xu+yv-v\times u\right)  ,
\]
the \textbf{conjugate} of $\alpha$ is $\overline{\alpha}\equiv\left(
x,-v\right)  $, and the \textbf{quadrance} of $\alpha$ is $N\left(
\alpha\right)  \equiv x^{2}+Q\left(  v\right)  $. The quaternion $\alpha$ is
\textbf{null} exactly when $N\left(  \alpha\right)  =0$.
\end{definition}

In coordinates, with $\alpha=\left(  x_{1},t_{1},r_{1},s_{1}\right)  $ and
$\beta=\left(  x_{2},t_{2},r_{2},s_{2}\right)  $, the product $\alpha
\otimes\beta=\left(  x,t,r,s\right)  $ has
\begin{align*}
x  &  =x_{1}x_{2}-t_{1}t_{2}-r_{1}r_{2}-s_{1}s_{2}\\
t  &  =x_{1}t_{2}+x_{2}t_{1}-r_{1}s_{2}+r_{2}s_{1}\\
r  &  =x_{1}r_{2}+x_{2}r_{1}-s_{1}t_{2}+s_{2}t_{1}\\
s  &  =x_{1}s_{2}+x_{2}s_{1}-t_{1}r_{2}+t_{2}r_{1}.
\end{align*}
Writing $\mathbf{i}\equiv\left(  0,1,0,0\right)  $, $\mathbf{j}\equiv\left(
0,0,1,0\right)  $, $\mathbf{k}\equiv\left(  0,0,0,1\right)  $ for the pure
standard basis quaternions, so that $\left(  x,t,r,s\right)  =x+t\mathbf{i}%
+r\mathbf{j}+s\mathbf{k}$, the product is determined by bilinearity and the
table
\[
\mathbf{i}\otimes\mathbf{i}=\mathbf{j}\otimes\mathbf{j}=\mathbf{k}%
\otimes\mathbf{k}=-1,\qquad\mathbf{j}\otimes\mathbf{i}=\mathbf{k}%
,\quad\mathbf{k}\otimes\mathbf{j}=\mathbf{i},\quad\mathbf{i}\otimes
\mathbf{k}=\mathbf{j},
\]
with $\mathbf{i}\otimes\mathbf{j}=-\mathbf{k}$, $\mathbf{j}\otimes
\mathbf{k}=-\mathbf{i}$ and $\mathbf{k}\otimes\mathbf{i}=-\mathbf{j}$.

\begin{theorem}
[Quaternion algebra]For quaternions $\alpha,\beta,\gamma$ over $\mathbb{F}$:

1. the product is bilinear, with identity $1=\left(  1,0\right)  $, and
associative: $\left(  \alpha\otimes\beta\right)  \otimes\gamma=\alpha
\otimes\left(  \beta\otimes\gamma\right)  $;

2. $\overline{\alpha\otimes\beta}=\overline{\beta}\otimes\overline{\alpha}$;

3. $\alpha\otimes\overline{\alpha}=\overline{\alpha}\otimes\alpha=N\left(
\alpha\right)  $;

4. $N\left(  \alpha\otimes\beta\right)  =N\left(  \alpha\right)  N\left(
\beta\right)  $;

5. a non-null quaternion is invertible, with $\alpha^{-1}=\overline{\alpha
}/N\left(  \alpha\right)  $, and a null quaternion is not.
\end{theorem}

\begin{proof}
Bilinearity and the identity are visible. For associativity, let
$\alpha=\left(  x,v\right)  $, $\beta=\left(  y,u\right)  $, $\gamma=\left(
z,w\right)  $. The scalar part of $\left(  \alpha\otimes\beta\right)
\otimes\gamma$ is
\[
\left(  xy-v\cdot u\right)  z-\left(  xu+yv-v\times u\right)  \cdot
w=xyz-z\left(  v\cdot u\right)  -x\left(  u\cdot w\right)  -y\left(  v\cdot
w\right)  +\left(  v\times u\right)  \cdot w
\]
and that of $\alpha\otimes\left(  \beta\otimes\gamma\right)  $ is
\[
x\left(  yz-u\cdot w\right)  -v\cdot\left(  yw+zu-u\times w\right)
=xyz-x\left(  u\cdot w\right)  -y\left(  v\cdot w\right)  -z\left(  v\cdot
u\right)  +v\cdot\left(  u\times w\right)  ,
\]
which agree by the scalar triple product identity $\left(  v\times u\right)
\cdot w=v\cdot\left(  u\times w\right)  $. The vector part of $\left(
\alpha\otimes\beta\right)  \otimes\gamma$ is
\[
xyw+xzu+yzv-z\left(  v\times u\right)  -x\left(  u\times w\right)  -y\left(
v\times w\right)  -\left(  v\cdot u\right)  w+\left(  v\times u\right)  \times
w
\]
and that of $\alpha\otimes\left(  \beta\otimes\gamma\right)  $ is
\[
xyw+xzu+yzv-z\left(  v\times u\right)  -x\left(  u\times w\right)  -y\left(
v\times w\right)  -\left(  u\cdot w\right)  v+v\times\left(  u\times w\right)
.
\]
The first six terms coincide, and by the vector triple product identity
$\left(  v\times u\right)  \times w=u\left(  v\cdot w\right)  -v\left(  u\cdot
w\right)  $ while $v\times\left(  u\times w\right)  =u\left(  v\cdot w\right)
-w\left(  v\cdot u\right)  $, so the remaining two terms on each side sum to
$u\left(  v\cdot w\right)  -v\left(  u\cdot w\right)  -w\left(  v\cdot
u\right)  $ on both. For 2,
\[
\overline{\beta}\otimes\overline{\alpha}=\left(  y,-u\right)  \otimes\left(
x,-v\right)  =\left(  xy-u\cdot v,\;-yv-xu-u\times v\right)  =\left(
xy-v\cdot u,\;-\left(  xu+yv-v\times u\right)  \right)  =\overline
{\alpha\otimes\beta}.
\]
For 3, $\left(  x,v\right)  \otimes\left(  x,-v\right)  =\left(  x^{2}+v\cdot
v,\;-xv+xv+v\times v\right)  =\left(  N\left(  \alpha\right)  ,0\right)  $,
and the other order likewise. For 4, by 1, 2 and 3,
\[
N\left(  \alpha\otimes\beta\right)  =\left(  \alpha\otimes\beta\right)
\otimes\overline{\alpha\otimes\beta}=\alpha\otimes\left(  \beta\otimes
\overline{\beta}\right)  \otimes\overline{\alpha}=N\left(  \beta\right)
\,\alpha\otimes\overline{\alpha}=N\left(  \alpha\right)  N\left(
\beta\right)  .
\]
For 5, if $N\left(  \alpha\right)  \neq0$ then 3 exhibits the inverse; if
$N\left(  \alpha\right)  =0$ and $\alpha\otimes\beta=1$ then 4 gives $0=1$.
\end{proof}

\begin{remark}
[Hamilton's convention]Hamilton's product is ours in the opposite order:
$\alpha\beta=\beta\otimes\alpha$, so that Hamilton has $\mathbf{ij}%
=\mathbf{k}$ where we have $\mathbf{i}\otimes\mathbf{j}=-\mathbf{k}$. The
reversal is forced by our use of row vectors acted on from the right, under
which $\rho_{1}\rho_{2}$ means $\rho_{1}$ first; the theorem below then reads
$\rho\left(  \alpha\otimes\beta\right)  =\rho\left(  \alpha\right)
\rho\left(  \beta\right)  $ with no reversal. Nothing is lost: by part 2 of
the theorem, conjugation $\alpha\mapsto\overline{\alpha}$ is an isomorphism
from Hamilton's algebra onto ours, and the opposite product $\otimes^{op}$ of
Section \ref{sec:product} is Hamilton's.
\end{remark}

\begin{corollary}
[Euler's four square identity]For any eight elements of $\mathbb{F}$,
\begin{align*}
&  \left(  x_{1}^{2}+t_{1}^{2}+r_{1}^{2}+s_{1}^{2}\right)  \left(  x_{2}%
^{2}+t_{2}^{2}+r_{2}^{2}+s_{2}^{2}\right) \\
&  =\left(  x_{1}x_{2}-t_{1}t_{2}-r_{1}r_{2}-s_{1}s_{2}\right)  ^{2}+\left(
x_{1}t_{2}+x_{2}t_{1}-r_{1}s_{2}+r_{2}s_{1}\right)  ^{2}\\
&  \qquad+\left(  x_{1}r_{2}+x_{2}r_{1}-s_{1}t_{2}+s_{2}t_{1}\right)
^{2}+\left(  x_{1}s_{2}+x_{2}s_{1}-t_{1}r_{2}+t_{2}r_{1}\right)  ^{2}.
\end{align*}

\end{corollary}

\begin{proof}
This is part 4 of the theorem written out in coordinates.
\end{proof}

Euler found this identity in 1748 \cite{EulerGoldbach}, and it is the
multiplicative step in Lagrange's theorem that every positive integer is a sum
of four squares: once every prime is such a sum, the identity extends the
property to all products. We use Lagrange's theorem in Section
\ref{sec:obstruction}; here we note that the geometry of rotations returns the
identity as a by-product. The quadrance of an anchor product lemma of Section
\ref{sec:product} is the special case $x_{1}=x_{2}=1$.

\subsection{The projective rotation theorem}

\label{subsec:projthm}

\begin{definition}
The \textbf{quaternion product of proportions} is
\[
\left(  x:v\right)  \otimes\left(  y:u\right)  \equiv\left(  xy-v\cdot
u\;:\;xu+yv-v\times u\right)  ,
\]
that is, the proportion of the quaternion product of any representatives.
\end{definition}

This is well defined since the quaternion product is bilinear: rescaling the
representatives rescales the product.

\begin{theorem}
[The product is total]If $\left(  x:v\right)  $ and $\left(  y:u\right)  $ are
non-null proportions then $\left(  x:v\right)  \otimes\left(  y:u\right)  $ is
a non-null proportion, with quadrance $N\left(  x,v\right)  N\left(
y,u\right)  $, and the product of proportions is associative. The non-null
proportions form a group under $\otimes$, with identity $\left(  1:0\right)  $
and inverse $\left(  x:v\right)  ^{-1}=\left(  x:-v\right)  $.
\end{theorem}

\begin{proof}
By parts 4, 1, 3 and 5 of the quaternion algebra theorem, since $\left(
x:-v\right)  $ is the proportion of $\overline{\alpha}$ and $\alpha
\otimes\overline{\alpha}=N\left(  \alpha\right)  $ is a non-zero scalar, whose
proportion is $\left(  1:0\right)  $.
\end{proof}

\begin{theorem}
[Sandwich formula]For a non-null proportion $\left(  x:v\right)  $ with
representative $\alpha=\left(  x,v\right)  $ and any vector $w$,
\[
w\,\rho\left(  x:v\right)  =\frac{\overline{\alpha}\otimes w\otimes\alpha
}{N\left(  \alpha\right)  }%
\]
where $w$ is identified with the pure quaternion $\left(  0,w\right)  $; the
right side is again pure.
\end{theorem}

\begin{proof}
First $\overline{\alpha}\otimes w=\left(  x,-v\right)  \otimes\left(
0,w\right)  =\left(  v\cdot w,\;xw+v\times w\right)  $. Then
\[
\left(  v\cdot w,\;xw+v\times w\right)  \otimes\left(  x,v\right)  =\left(
x\left(  v\cdot w\right)  -\left(  xw+v\times w\right)  \cdot v,\;\left(
v\cdot w\right)  v+x\left(  xw+v\times w\right)  -\left(  xw+v\times w\right)
\times v\right)  .
\]
The scalar part is $x\left(  v\cdot w\right)  -x\left(  w\cdot v\right)
-0=0$. In the vector part, $-\left(  xw\right)  \times v=x\left(  v\times
w\right)  $ and $-\left(  v\times w\right)  \times v=v\times\left(  v\times
w\right)  =v\left(  v\cdot w\right)  -wQ\left(  v\right)  $ by the vector
triple product identity, so the vector part is
\[
\left(  x^{2}-Q\left(  v\right)  \right)  w+2x\left(  v\times w\right)
+2\left(  v\cdot w\right)  v.
\]
On the other side, by the cross product lemma and part 1 of the corollary of
Section \ref{sec:anchors}, $wA_{v}=v\times w$ and $wA_{v}^{2}=\left(  w\cdot
v\right)  v-Q\left(  v\right)  w$, so
\[
N\left(  \alpha\right)  \,w\rho\left(  x:v\right)  =\left(  x^{2}+Q\left(
v\right)  \right)  w+2x\left(  v\times w\right)  +2\left(  w\cdot v\right)
v-2Q\left(  v\right)  w,
\]
which is the same.
\end{proof}

\begin{theorem}
[Projective rotation theorem]The map $\left(  x:v\right)  \mapsto\rho\left(
x:v\right)  $ is a bijection from the non-null proportions of $P^{3}\left(
\mathbb{F}\right)  $ onto $SO\left(  3,\mathbb{F}\right)  $, and it is
multiplicative:
\[
\rho\left(  \left(  x:v\right)  \otimes\left(  y:u\right)  \right)
=\rho\left(  x:v\right)  \rho\left(  y:u\right)  .
\]
Its inverse is given by antisymmetrization: if $p\left(  \rho\right)  \neq1$
then $\rho=\rho\left(  1+\operatorname*{tr}\rho:w\right)  $ where $A_{w}%
=2\rho^{as}$, while if $p\left(  \rho\right)  =1$ then $\rho=\rho\left(
0:v\right)  $ for $v$ any non-zero row of $I+\rho$.
\end{theorem}

\begin{proof}
\emph{Multiplicativity}: with representatives $\alpha=\left(  x,v\right)  $
and $\beta=\left(  y,u\right)  $, the sandwich formula applied twice, then
associativity and part 2 of the quaternion algebra theorem, give for any
vector $w$
\[
w\,\rho\left(  \alpha\right)  \rho\left(  \beta\right)  =\frac{\overline
{\beta}\otimes\left(  \overline{\alpha}\otimes w\otimes\alpha\right)
\otimes\beta}{N\left(  \alpha\right)  N\left(  \beta\right)  }=\frac
{\overline{\alpha\otimes\beta}\otimes w\otimes\left(  \alpha\otimes
\beta\right)  }{N\left(  \alpha\otimes\beta\right)  }=w\,\rho\left(
\alpha\otimes\beta\right)  .
\]

\emph{Surjectivity}: a rotation with $p\neq1$ is a cap (Section
\ref{sec:anchorrot}), hence $\rho\left(  1:w\right)  $ with $A_{w}=A\left(
\rho\right)  =\frac{2}{1+\operatorname*{tr}\rho}\rho^{as}$, which is the
stated recipe after rescaling by $1+\operatorname*{tr}\rho$; a half turn is
$\rho\left(  0:v\right)  $, and its axis vector spans the row space of
$I+\rho_{\left[  v\right]  }=\frac{2}{Q\left(  v\right)  }v^{T}v$.

\emph{Injectivity}: by the half spread of a proportion, caps ($x\neq0$,
$p\neq1$) and half turns ($x=0$, $p=1$) do not mix. On the chart $x\neq0$,
normalize $x=1$: injectivity is part 5 of the theorem that caps are rotations.
At infinity, distinct lines $\left[  v\right]  $ give distinct half turns by
the half turns theorem of Section \ref{sec:reflections}, and $\left(
0:v\right)  ,\left(  0:\lambda v\right)  $ are the same proportion.
\end{proof}

\begin{corollary}
Writing $\mathbb{H}_{\mathbb{F}}^{\ast}$ for the group of non-null quaternions
under $\otimes$, and $\mathbb{F}^{\ast}$ for the non-zero scalars inside it,
\[
SO\left(  3,\mathbb{F}\right)  \cong\mathbb{H}_{\mathbb{F}}^{\ast}%
/\mathbb{F}^{\ast},
\]
the non-null proportions under the quaternion product. Over $\mathbb{Q}$ and
over ordered fields, where no null quaternions exist, this is all of $P^{3}$:
\textbf{$SO\left(  3,\mathbb{Q}\right)  $ is $P^{3}\left(  \mathbb{Q}\right)
$ equipped with the projective quaternion product.}
\end{corollary}

The four breakdowns of Section \ref{sec:breakdowns} are now resolved: the half
turns are the points $\left(  0:v\right)  $ at infinity; the product is total
on non-null proportions, with multiplicative quadrance; associativity holds
unconditionally, being the associativity of the quaternion algebra; and the
excluded anchors are the affine traces of null proportions---not missing
rotations, but non-rotations.

\subsection{The matrix model}

\label{subsec:matrix}

Let $\iota$ denote a square root of $-1$: an element of $\mathbb{F}$ if $-1$
is a square there, and otherwise an adjoined one, with $\mathbb{F}\left[
\iota\right]  \equiv\mathbb{F}\left[  X\right]  /\left(  X^{2}+1\right)  $ a
quadratic extension field. Write
\[
J\equiv\left(
\begin{array}
[c]{cc}%
0 & -1\\
1 & 0
\end{array}
\right)  ,\qquad K\equiv\left(
\begin{array}
[c]{cc}%
0 & 1\\
1 & 0
\end{array}
\right)  ,\qquad D\equiv\left(
\begin{array}
[c]{cc}%
1 & 0\\
0 & -1
\end{array}
\right)  .
\]

\begin{theorem}
[Matrix model]The map
\[
\mu\left(  x+t\mathbf{i}+r\mathbf{j}+s\mathbf{k}\right)  \equiv xI+tJ+\iota
rK+\iota sD=\left(
\begin{array}
[c]{cc}%
x+\iota s & -t+\iota r\\
t+\iota r & x-\iota s
\end{array}
\right)
\]
is an injective linear map from the quaternions over $\mathbb{F}$ into the
$2\times2$ matrices over $\mathbb{F}\left[  \iota\right]  $, with
\[
\mu\left(  \alpha\otimes\beta\right)  =\mu\left(  \alpha\right)  \mu\left(
\beta\right)  ,\qquad\det\mu\left(  \alpha\right)  =N\left(  \alpha\right)
,\qquad\operatorname*{tr}\mu\left(  \alpha\right)  =2x,
\]
and $\mu\left(  \overline{\alpha}\right)  $ is the adjugate of $\mu\left(
\alpha\right)  $. In particular, for the rotation $\rho=\rho\left(
x:v\right)  $ with representative $\alpha=\left(  x,v\right)  $,
\[
1-p\left(  \rho\right)  =\frac{\left(  \operatorname*{tr}\mu\left(
\alpha\right)  \right)  ^{2}}{4\det\mu\left(  \alpha\right)  }.
\]
If $-1$ is a square in $\mathbb{F}$ then $\mu$ is an isomorphism onto all of
$M_{2}\left(  \mathbb{F}\right)  $.
\end{theorem}

\begin{proof}
Linearity and injectivity are visible from the four independent entries. For
multiplicativity it suffices, by bilinearity, to check the basis: $\mu\left(
\mathbf{i}\right)  =J$, $\mu\left(  \mathbf{j}\right)  =\iota K$, $\mu\left(
\mathbf{k}\right)  =\iota D$ each square to $-I$, and
\[
\mu\left(  \mathbf{j}\right)  \mu\left(  \mathbf{i}\right)  =\left(
\begin{array}
[c]{cc}%
\iota & 0\\
0 & -\iota
\end{array}
\right)  =\mu\left(  \mathbf{k}\right)  ,\quad\mu\left(  \mathbf{k}\right)
\mu\left(  \mathbf{j}\right)  =\left(
\begin{array}
[c]{cc}%
0 & -1\\
1 & 0
\end{array}
\right)  =\mu\left(  \mathbf{i}\right)  ,\quad\mu\left(  \mathbf{i}\right)
\mu\left(  \mathbf{k}\right)  =\left(
\begin{array}
[c]{cc}%
0 & \iota\\
\iota & 0
\end{array}
\right)  =\mu\left(  \mathbf{j}\right)  ,
\]
matching the multiplication table, with the reversed products giving the
negatives. The determinant is $\left(  x+\iota s\right)  \left(  x-\iota
s\right)  -\left(  -t+\iota r\right)  \left(  t+\iota r\right)  =x^{2}%
+s^{2}+t^{2}+r^{2}$, the trace is $2x$, and the adjugate of $\mu\left(
\alpha\right)  $, obtained by swapping the diagonal entries and negating the
others, is $\mu\left(  x,-t,-r,-s\right)  $. The half spread formula is
$1-p=x^{2}/N$ rewritten. When $\iota\in\mathbb{F}$, $\mu$ is an injective
linear map between four dimensional spaces over $\mathbb{F}$, hence a bijection.
\end{proof}

For $\mathbb{F}=\mathbb{R}$, so that $\mathbb{F}\left[  \iota\right]  $ is the
complex field, let
\[
\tau_{1}\equiv\left(
\begin{array}
[c]{cc}%
0 & 1\\
1 & 0
\end{array}
\right)  ,\qquad\tau_{2}\equiv\left(
\begin{array}
[c]{cc}%
0 & -\iota\\
\iota & 0
\end{array}
\right)  ,\qquad\tau_{3}\equiv\left(
\begin{array}
[c]{cc}%
1 & 0\\
0 & -1
\end{array}
\right)
\]
be the Pauli matrices, usually written $\sigma_{1},\sigma_{2},\sigma_{3}$; we
avoid that notation since $\sigma_{v}$ denotes a reflection. Then
$J=-\iota\tau_{2}$, $\iota K=\iota\tau_{1}$ and $\iota D=\iota\tau_{3}$, so
that
\[
\mu\left(  \alpha\right)  =xI+\iota\left(  r\tau_{1}-t\tau_{2}+s\tau
_{3}\right)  .
\]
When $N\left(  \alpha\right)  =1$ these are the usual $SU\left(  2\right)  $
matrices \cite{AltmannBook}. Thus the standard Pauli--spinor description of
spatial rotations is already present in the matrix model; in the usual physics
conventions the three coordinates appear in a different order and with
different signs. The projective formulation differs only in refusing to impose
the normalization $N=1$.

The identity
\[
1-p=\frac{\left(  \operatorname*{tr}\mu\left(  \alpha\right)  \right)  ^{2}}
{4\det\mu\left(  \alpha\right)  }
\]
is especially useful because it survives unchanged in the relativistic
companion \cite{WildbergerRelativistic}. There the basic algebra is
$M_{2}\left(  \mathbb{F}\right)  $ itself, and its projective action gives the
rotations and boosts of the quadratic form of signature $\left(  1,2\right)
$. The Euclidean and relativistic theories are therefore parallel projective
constructions, distinguished by the underlying quadratic algebra.

\begin{theorem}
[Rotations over a finite field]Over $\mathbb{F}_{q}$ with $q$ odd, the
quaternion algebra is isomorphic to $M_{2}\left(  \mathbb{F}_{q}\right)  $,
the null proportions number $\left(  q+1\right)  ^{2}$, and
\[
SO\left(  3,\mathbb{F}_{q}\right)  \cong PGL_{2}\left(  \mathbb{F}_{q}\right)
\qquad\text{of order }q\left(  q^{2}-1\right)  .
\]

\end{theorem}

\begin{proof}
If $q\equiv1$ modulo $4$ then $-1$ is a square and the matrix model gives the
isomorphism directly. In general, the algebra has zero divisors: by the null
vectors theorem of Section \ref{sec:vector} there is a non-zero null vector
$v$, and the pure quaternion $\left(  0,v\right)  $ is then null, hence not
invertible by part 5 of the quaternion algebra theorem. A four dimensional
quaternion algebra over a field is either a division algebra or isomorphic to
the $2\times2$ matrices \cite{Lam}, \cite{Voight}, so the second alternative
holds. Under the isomorphism $N$ becomes the determinant, so null quaternions
are singular matrices, of which there are $q^{4}-\left(  q^{2}-1\right)
\left(  q^{2}-q\right)  =q^{3}+q^{2}-q$ including zero; the non-zero ones give
$\left(  q^{3}+q^{2}-q-1\right)  /\left(  q-1\right)  =\left(  q+1\right)
^{2}$ null proportions. The non-null proportions are the invertible matrices
modulo scalars, that is $PGL_{2}\left(  \mathbb{F}_{q}\right)  $, of order
$\left(  q^{2}-1\right)  \left(  q^{2}-q\right)  /\left(  q-1\right)
=q\left(  q^{2}-1\right)  $; and this is $SO\left(  3,\mathbb{F}_{q}\right)  $
by the projective rotation theorem.
\end{proof}

\begin{example}
Over $\mathbb{F}_{5}$ there are $36$ null proportions and $120$ rotations.
Among them are the $25$ half turns about the $25$ non-null lines (the
projective plane over $\mathbb{F}_{5}$ has $31$ points, of which $6$ lie on
the null conic), and the parabolic rotations of Section \ref{sec:cap}.
\end{example}

\begin{remark}
[Quaternions and dihedrons]Suppose $-1$ is not a square in $\mathbb{F}$, and
let $M\mapsto\overline{M}$ apply the automorphism $\iota\mapsto-\iota$ of
$\mathbb{F}\left[  \iota\right]  $ to each entry. The image of $\mu$ consists
of the matrices $\left(
\begin{array}
[c]{cc}%
a & -\overline{c}\\
c & \overline{a}%
\end{array}
\right)  $, with $a=x+\iota s$ and $c=t+\iota r$; these are exactly the
matrices $M$ with $J\overline{M}J^{-1}=M$. Replacing this condition by
$\overline{M}=M$ selects instead $M_{2}\left(  \mathbb{F}\right)  $, which is
the algebra of dihedrons used in the relativistic companion
\cite{WildbergerRelativistic}; there a dihedron $\left(  x,t,r,s\right)  $ has
the matrix
\[
\mu_{rel}\left(  x,t,r,s\right)  \equiv\left(
\begin{array}
[c]{cc}%
x+s & r-t\\
r+t & x-s
\end{array}
\right)  ,
\]
and $\mu\left(  x,t,r,s\right)  =\mu_{rel}\left(  x,t,\iota r,\iota s\right)
$. Thus the quaternion and dihedron algebras are two $\mathbb{F}$-forms of
$M_{2}\left(  \mathbb{F}\left[  \iota\right]  \right)  $. On vectors the
change is $v\mapsto vS$, where $S=\operatorname*{diag}\left(  1,\iota
,\iota\right)  $ and $S^{2}=\operatorname*{diag}\left(  1,-1,-1\right)  $.
This changes the relativistic quadrance $t^{2}-r^{2}-s^{2}$ into the Euclidean
quadrance $t^{2}+r^{2}+s^{2}$. The companion paper develops the resulting
Lorentz rotations and boosts in detail. Over finite fields the two algebra
forms coincide; over $\mathbb{Q}$ one is a division algebra and the other is a
matrix algebra.
\end{remark}

\subsection{Heritage of the quaternion product}

\label{subsec:heritage}

The main formulas in this section are classical. Euler gave rational
parametrizations of orthogonal matrices in the eighteenth century
\cite{EulerE407}, and his four-square identity already contains the norm
multiplication. Rodrigues gave the four component composition law in 1840
\cite{Rodrigues}. Related formulas occur in unpublished work of Gauss
\cite{GaussMutationen}. Hamilton then recognized the associative quaternion
algebra behind them \cite{Hamilton}, and Cayley connected the algebra directly
with rotations \cite{Cayley2}. Modern treatments include \cite{AltmannBook},
\cite{ConwaySmith}, \cite{Kuipers}.

Homogeneous quaternion coordinates, Rodrigues or Gibbs parameters
\cite{GibbsWilson}, and the real identification $SO\left(  3,\mathbb{R}%
\right)  \simeq P^{3}\left(  \mathbb{R}\right)  $ are therefore not new
ingredients. The point here is their organization over the ground field
itself. Over $\mathbb{Q}$ the projective quaternion group contains every
rational rotation, while the norm-one rational quaternions do not. The next
section measures this difference exactly.

\section{The obstruction over the rational numbers}

\label{sec:obstruction}

Every rotation is now a proportion $\left(  x:v\right)  $, and every
proportion carries the square class of its quadrance $N\left(  x,v\right)
=x^{2}+Q\left(  v\right)  $, which by the totality theorem of Section
\ref{sec:projective} is multiplicative. Write $\left(  \mathbb{F}^{\ast
}\right)  ^{2}$ for the group of non-zero squares, $\mathbb{F}^{\ast}/\left(
\mathbb{F}^{\ast}\right)  ^{2}$ for the group of \textbf{square classes}, and
$\left[  c\right]  $ for the square class of a non-zero $c$. So each rotation
acquires an invariant in the group of square classes, and this invariant is
computable in closed form.

\begin{theorem}
[Quadrance class of a rotation]The map
\[
\chi:SO\left(  3,\mathbb{F}\right)  \longrightarrow\mathbb{F}^{\ast}/\left(
\mathbb{F}^{\ast}\right)  ^{2}%
\]
sending a rotation to the square class of the quadrance of any of its
proportion representatives is a well defined homomorphism, and
\[
\chi\left(  \rho\right)  =\left[  1-p\left(  \rho\right)  \right]  \text{ if
}p\left(  \rho\right)  \neq1,\qquad\chi\left(  \rho_{\left[  v\right]
}\right)  =\left[  Q\left(  v\right)  \right]  .
\]

\end{theorem}

\begin{proof}
Rescaling a representative by $\lambda$ multiplies the quadrance by
$\lambda^{2}$, so the square class is well defined, and multiplicativity is
the totality theorem. For $p\neq1$ take the representative $\left(
1:v\right)  $ with anchor vector $v$: then $N=1+Q\left(  v\right)  =\frac
{1}{1-p}$ by the half spread identities, and $\left[  \frac{1}{1-p}\right]
=\left[  1-p\right]  $. For a half turn take $\left(  0:v\right)  $.
\end{proof}

\begin{corollary}
[Spinor norm]For non-null vectors $v_{1}$ and $v_{2}$,
\[
\chi\left(  \sigma_{v_{1}}\sigma_{v_{2}}\right)  =\left[  Q\left(
v_{1}\right)  Q\left(  v_{2}\right)  \right]  .
\]

\end{corollary}

\begin{proof}
Write $d\equiv v_{1}\cdot v_{2}$. If $d\neq0$, the anchor of two reflections
theorem gives the anchor vector $\frac{1}{d}v_{1}\times v_{2}$, so by the
Lagrange identity $\chi=\left[  1+\frac{Q\left(  v_{1}\times v_{2}\right)
}{d^{2}}\right]  =\left[  \frac{Q\left(  v_{1}\right)  Q\left(  v_{2}\right)
}{d^{2}}\right]  =\left[  Q\left(  v_{1}\right)  Q\left(  v_{2}\right)
\right]  $. If $d=0$, then $v_{1}$ and $v_{2}$ are independent, $v_{1}\times
v_{2}$ has quadrance $Q\left(  v_{1}\right)  Q\left(  v_{2}\right)  \neq0$,
and $\sigma_{v_{1}}\sigma_{v_{2}}$ fixes $v_{1}\times v_{2}$ and negates
$v_{1}$ and $v_{2}$, which span $\left(  v_{1}\times v_{2}\right)  ^{\perp}$.
By the half turns theorem it is $\rho_{\left[  v_{1}\times v_{2}\right]  }$,
with class $\left[  Q\left(  v_{1}\times v_{2}\right)  \right]  =\left[
Q\left(  v_{1}\right)  Q\left(  v_{2}\right)  \right]  $.
\end{proof}

By the two reflections theorem this computes $\chi$ on every rotation, and
identifies it with the classical \textbf{spinor norm} of the theory of
quadratic forms \cite{Dieudonne}, \cite{Lam}.

\begin{theorem}
[Surjectivity]Over $\mathbb{Q}$ the homomorphism $\chi$ is onto the group
$\mathbb{Q}^{+}/\left(  \mathbb{Q}^{\ast}\right)  ^{2}$ of square classes of
positive rationals $\mathbb{Q}^{+}$, which is infinite.
\end{theorem}

\begin{proof}
For a positive rational $c=a/b$, the positive integer $ab$ is a sum of four
integer squares by the theorem of Lagrange, so $c=ab/b^{2}$ is a sum of four
rational squares, giving a proportion of quadrance exactly $c$ and a rotation
of class $\left[  c\right]  $. Positivity is forced: over $\mathbb{Q}$ every
quadrance $x^{2}+Q\left(  v\right)  $ of a non-zero vector is positive. The
classes $\left[  2\right]  ,\left[  3\right]  ,\left[  5\right]  ,\left[
7\right]  ,\ldots$ of the primes are pairwise distinct, so the group is infinite.
\end{proof}

\begin{corollary}
[The obstruction]A rotation $\rho\in SO\left(  3,\mathbb{Q}\right)  $ arises
from a rational quaternion of quadrance $1$ exactly when $\chi\left(
\rho\right)  $ is trivial, that is when $1-p\left(  \rho\right)  $ is a square
(respectively $Q\left(  v\right)  $ is a square, for a half turn). These
rotations form a subgroup of infinite index in $SO\left(  3,\mathbb{Q}\right)
$.
\end{corollary}

\begin{example}
The quarter turn $\left(  t,r,s\right)  \mapsto\left(  t,-s,r\right)  $ about
the first coordinate axis is $\rho\left(  1:1:0:0\right)  $, with $p=\frac
{1}{2}$ and $\chi=\left[  \frac{1}{2}\right]  =\left[  2\right]  $,
non-trivial: no rational quaternion of quadrance $1$ produces it, though the
proportion $\left(  1:1:0:0\right)  $ produces it effortlessly. The $3$%
--$4$--$5$ rotation $\rho\left(  2:1:0:0\right)  $ of Section
\ref{sec:product}, about the same axis, has $p=\frac{1}{5}$ and $\chi=\left[
\frac{4}{5}\right]  =\left[  5\right]  $, also non-trivial.
\end{example}

Thus rational unit quaternions reach a subgroup of infinite index in
$SO\left(  3,\mathbb{Q}\right)  $. The projective quaternion representation
has no such restriction. The difference is exactly the spinor norm.

\subsection{Existence of rotations with prescribed axis and half spread}

\label{subsec:existence}

\begin{theorem}
[Existence]Let $v$ be non-null and $p\in\mathbb{F}$ with $p\neq0,1$. A
rotation with axis $\left[  v\right]  $ and half spread $p$ exists precisely
when
\[
Q\left(  v\right)  \,p\left(  1-p\right)  \text{ is a non-zero square in
}\mathbb{F},
\]
equivalently when $Q\left(  v\right)  \,s$ is a square, where $s=4p\left(
1-p\right)  $ is the spread. When the condition holds there are exactly two
such rotations, mutually inverse, distinguished by their handedness. For $p=1$
there is exactly one, the half turn $\rho_{\left[  v\right]  }$; for $p=0$,
over a field whose only null vector is zero, only the identity.
\end{theorem}

\begin{proof}
A rotation with $p\neq0,1$ has anchor $A_{w}$, and its fixed vectors form
exactly the line $\left[  w\right]  $: the eigenvalue $1$ of the
characteristic polynomial $\left(  X-1\right)  \left(  X^{2}-2\left(
1-2p\right)  X+1\right)  $ is simple, since $X=1$ in the quadratic factor
gives $4p\neq0$. So the axis condition forces $w=\lambda v$ with $\lambda
\neq0$, and the half spread condition, via the half twist, forces
\[
\lambda^{2}Q\left(  v\right)  =\frac{p}{1-p},
\]
solvable for $\lambda$ exactly when $\frac{p}{\left(  1-p\right)  Q\left(
v\right)  }$ is a square; multiplying by the square $\left(  \left(
1-p\right)  Q\left(  v\right)  \right)  ^{2}$ identifies this class with that
of $Q\left(  v\right)  p\left(  1-p\right)  $, and multiplying by $4$ gives
the spread form. The two solutions $\pm\lambda$ give the two anchor vectors
$\pm\lambda v$, hence mutually inverse rotations, distinguished by handedness
as in Section \ref{sec:handedness}. The case $p=1$ is the half turns theorem;
for $p=0$ the anchor $A_{w}$ has $Q\left(  w\right)  =0$, so $w=0$ when the
only null vector is zero.
\end{proof}

\begin{example}
[Rotations about a coordinate axis]For $v=\left(  1,0,0\right)  $ the
condition is that $p\left(  1-p\right)  $ be a square, and the solutions of
$p\left(  1-p\right)  =\mu^{2}$ with $\mu\in\mathbb{Q}$ are exactly
\[
p=\frac{\lambda^{2}}{1+\lambda^{2}},\qquad\lambda\in\mathbb{Q},
\]
with $1-2p=\frac{1-\lambda^{2}}{1+\lambda^{2}}$: the achievable amounts of
rotation about a coordinate axis correspond exactly to the Pythagorean
triples, with the quarter turn at $\lambda=1$ and the $3$--$4$--$5$ rotation
at $\lambda=\frac{1}{2}$.
\end{example}

\begin{example}
[No rational quarter turn about the diagonal]For $v=\left(  1,1,1\right)  $
and $p=\frac{1}{2}$ the condition asks that $3\cdot\frac{1}{4}$ be a square:
it is not. There is no rational quarter turn about the main diagonal. But
$p=\frac{3}{4}$ asks that $3\cdot\frac{3}{16}$ be a square, and it is: the
rotation is $c\left(  A_{\left(  1,1,1\right)  }\right)  $ itself, with half
twist $Q=3$. Which amounts of rotation an axis supports is governed by the
square class $\left[  Q\left(  v\right)  \right]  $, an arithmetic fingerprint
of the axis.
\end{example}

Over $\mathbb{Q}$, for $0<p<1$ the quadratic factor $X^{2}-2\left(
1-2p\right)  X+1$ has discriminant $-16p\left(  1-p\right)  <0$, so a rational
rotation other than the identity and the half turns has no eigenvalue in
$\mathbb{Q}$ other than $1$: in the language of the relativistic companion
\cite{WildbergerRelativistic}, every such rotation is elliptic.

Over a finite field $\mathbb{F}_{q}$ of odd characteristic there are two
square classes. Under $SO\left(  3,\mathbb{F}_{q}\right)  \cong PGL_{2}\left(
\mathbb{F}_{q}\right)  $, the norm-one quaternions give $PSL_{2}\left(
\mathbb{F}_{q}\right)  $, an index two subgroup. For a fixed non-null axis
$v$, the square condition on $p\in\mathbb{F}_{q}\setminus\left\{  0,1\right\}
$ holds for
\[
\frac{q-2-\eta\left(  -Q\left(  v\right)  \right)  }{2}
\]
values, where $\eta\left(  c\right)  $ is $1$, $-1$ or $0$ according as $c$ is
a non-zero square, a non-square or $0$ in $\mathbb{F}_{q}$. (These values are
the $p$-coordinates of the points of the conic $\left(  p-\frac{1}{2}\right)
^{2}+Q\left(  v\right)  y^{2}=\frac{1}{4}$ with $y\neq0$; the conic has
$q-\eta\left(  -Q\left(  v\right)  \right)  $ points, two of them with $y=0$,
and the rest pair off as $\pm y$.) Thus the local obstruction is roughly half
of the possible half spreads, with the exact count depending on the square
class of the axis. Over $\mathbb{Q}$ the square-class obstruction has
infinitely many values.

\subsection{Ray proportions and spin}

\label{subsec:ray}

Suppose now that $\mathbb{F}$ is ordered. A \textbf{ray proportion} is a
non-zero quaternion $\left(  x,v\right)  $ taken up to multiplication by a
positive scalar. Each projective proportion splits into two rays, represented
by $\left(  x,v\right)  $ and $\left(  -x,-v\right)  $.

The quaternion product respects positive rescaling. Since the Euclidean
quaternion norm is positive on non-zero vectors over an ordered field, the ray
proportions form a group. The map
\[
\text{quaternion rays}\longrightarrow SO\left(  3,\mathbb{F}\right)
\]
is surjective and two--to--one. Its kernel consists of the two scalar rays
represented by $1$ and $-1$.

Over $\mathbb{R}$ every positive ray has a unique representative of norm $1$.
The ray group is then the usual unit-quaternion group
\[
SU\left(  2\right)  =Spin\left(  3\right)  ,
\]
and the map above is the standard spin double cover of $SO\left(
3,\mathbb{R}\right)  $.

Over $\mathbb{Q}$ the situation is more arithmetic. A positive rational
quadrance need not have a rational square root, so a rational quaternion ray
need not contain a rational unit quaternion. The rational points of the
algebraic spin group, equivalently the norm-one rational quaternions, map only
onto the kernel of the spinor norm $\chi$. By contrast the ray group
\[
\mathbb{H}_{\mathbb{Q}}^{\ast}/\mathbb{Q}^{+}
\]
still gives a two--to--one cover of all of $SO\left(  3,\mathbb{Q}\right)  $.
Thus the familiar spin picture survives rationally, but its complete rational
form is naturally projective rather than normalized.

The same distinction between projective and normalized spin data occurs in the
relativistic companion \cite{WildbergerRelativistic}, where the basic
quadratic algebra is split and null directions are present from the start, and
in the dihedron setting of \cite{WildbergerDihedrons}.

\section{Concluding remarks}

\label{sec:conclusion}

\subsection{What the projective formulation adds}

The basic ingredients of this paper are classical: Rodrigues parameters, the
Cayley transform, quaternions and homogeneous coordinates all have a long
history. The new point is the way they fit together over the ground field.

The half spread
\[
p=\frac{3-\operatorname*{tr}\rho}{4}
\]
measures the amount of a rotation without introducing an angle. On the affine
chart, the anchor is recovered directly from the antisymmetric part of the
rotation matrix. Its quadrance is the half twist $p/\left(  1-p\right)  $, and
the anchor product gives composition by vector arithmetic.

The affine chart has four exceptional features: half turns lie outside it, the
anchor product has a forbidden denominator, associativity is only conditional
there, and over some fields the quadric $Q=-1$ is excluded. Quaternion
proportions remove all four at once. The result is the group isomorphism
\[
SO\left(  3,\mathbb{F}\right)  \cong\mathbb{H}_{\mathbb{F}}^{\ast}%
/\mathbb{F}^{\ast},
\]
where only non-null quaternion proportions are used. Over $\mathbb{Q}$ every
non-zero quaternion is non-null, so this is all of $P^{3}\left(
\mathbb{Q}\right)  $.

The projective viewpoint also exposes an arithmetic invariant which
normalization hides. The square class of the quaternion quadrance is the
spinor norm
\[
\chi:SO\left(  3,\mathbb{Q}\right)  \longrightarrow\mathbb{Q}^{+}/\left(
\mathbb{Q}^{\ast}\right)  ^{2}.
\]
It is onto. Rational norm-one quaternions therefore give only the kernel of
$\chi$, a subgroup of infinite index. Quaternion proportions give every
rational rotation.

\subsection{Physics and the relativistic parallel}

Over the real numbers the matrix model is the usual Pauli-matrix model of
quaternions. Norm-one representatives give $SU\left(  2\right)  $ and the
standard spin double cover of $SO\left(  3\right)  $. The present formulation
keeps the same multiplication but treats the four quaternion coordinates
homogeneously. This is useful whenever the data are naturally exact or algebraic.

The same construction has a direct relativistic parallel. In three dimensional
Minkowski geometry the positive Euclidean quaternion algebra is replaced by
the split $2\times2$ matrix algebra. Rotations and boosts are then described
by projective matrix proportions, with null directions and parabolic
transformations appearing naturally. The Euclidean and relativistic theories
are two forms of the same $2\times2$ algebra after adjoining a square root of
$-1$. The companion paper \cite{WildbergerRelativistic} develops this side of
the story.

\subsection{Computation}

All formulas in the present theory use field operations. Composition of
projective rotations is a four component quaternion product. The half spread
is obtained from a trace. Away from half turns the anchor is obtained by
antisymmetrization and one scalar division. Equality of proportions is checked
by cross multiplication.

Over $\mathbb{Q}$ these operations may be carried out exactly. No square-root
normalization is required. This does not by itself imply that every numerical
implementation will be faster than a well-designed floating point quaternion
library \cite{Shuster}; that depends on the application and the arithmetic
being used. The projective representation is instead an exact alternative
which retains the ground field throughout. It may be useful in symbolic
computation, exact kinematics and situations where normalization is undesirable.

\subsection{Open problems}

\begin{problem}
Classify the operations
\[
v\otimes u=\frac{v+u+\gamma\,v\times u}{1+\delta\,v\cdot u}
\]
with $\gamma\neq0$ which are associative wherever defined. Conjugating the
anchor product and its opposite by the rescaling $v\mapsto\lambda v$ gives the
associative cases $\gamma=\pm\lambda$, $\delta=-\lambda^{2}$. Is
$\delta=-\gamma^{2}$ necessary apart from degenerate operations?
\end{problem}

\begin{problem}
Count and classify the rotations of $\mathbb{F}_{q}^{3}$ by half spread,
spinor norm and conjugacy type. In particular describe the parabolic classes
on null axes and the distribution of half spreads on each square class of axis.
\end{problem}

\begin{problem}
Study the kernel and image of the spinor norm on natural finitely generated
subgroups of $SO\left(  3,\mathbb{Q}\right)  $, and determine the possible
spinor norms of rational rotations of finite order.
\end{problem}

\begin{problem}
Replace $t^{2}+r^{2}+s^{2}$ by a general non-degenerate ternary quadratic
form. The corresponding quaternion algebra should give the projective rotation
group in the same way. The present Euclidean theory and the relativistic
companion are the two basic examples.
\end{problem}

\subsection{The projective viewpoint}

A rotation can be described by a unit axis and an angle, or by four field
elements up to a common non-zero scale. Over $\mathbb{R}$ these descriptions
are readily converted into one another. Over $\mathbb{Q}$ they are not:
normalization can leave the field, while projectivization does not.

This is the main lesson of the paper. The affine Rodrigues--Cayley theory is a
chart. Quaternion proportions give the complete object. Over the rational
numbers that object is exactly $P^{3}\left(  \mathbb{Q}\right)  $ with its
quaternion product, and its arithmetic is visible through half spread,
quadrance class and spinor norm.

\end{document}